\documentclass[11pt]{amsart}
\usepackage[a4paper,hmargin=29mm,vmargin=25mm]{geometry}
\usepackage{amsmath,amssymb,amsthm,amscd,mathtools,mathrsfs}
\usepackage{enumitem}
\usepackage{xcolor}
\newcommand{\revnotation}[1]{\begingroup\color{.}#1\endgroup}

\usepackage[hidelinks]{hyperref}
\setlist[enumerate]{leftmargin=*,label=\textup{(\roman*)}}
\numberwithin{equation}{section}
\newtheorem{theorem}{Theorem}[section]
\newtheorem*{theorem*}{Theorem}
\newtheorem{proposition}[theorem]{Proposition}
\newtheorem{lemma}[theorem]{Lemma}
\newtheorem{corollary}[theorem]{Corollary}
\theoremstyle{definition}
\newtheorem{definition}[theorem]{Definition}
\newtheorem{question}[theorem]{Question}
\newtheorem{example}[theorem]{Example}
\newtheorem*{example*}{Example}
\theoremstyle{remark}

\newcommand{\C}{\mathbb C}
\newcommand{\PP}{\mathbb P}
\newcommand{\OO}{\mathcal O}
\newcommand{\mm}{\mathfrak m}
\newcommand{\pr}{\operatorname{pr}}
\newcommand{\id}{\operatorname{id}}
\newcommand{\rk}{\operatorname{rank}}
\newcommand{\an}{\mathrm{an}}
\newcommand{\red}{\mathrm{red}}
\newcommand{\jet}{\mathfrak{j}}
\title[Uniform finite determination for smooth rational curves]{Uniform finite determination for smooth minimal rational curves on Fano manifolds}
\author{Baohua Fu}
\author{Cenhao Li}
\author{Qifeng Li}
\hypersetup{pdftitle={Uniform finite determination for smooth minimal rational curves on Fano manifolds},pdfauthor={Baohua Fu, Cenhao Li and Qifeng Li}}

\address{Baohua Fu, State Key Laboratory of Mathematical Sciences, Morningside Center of Mathematics, Academy of Mathematics and Systems Science, Chinese Academy of Sciences, Beijing 100190, China; and School of Mathematical Sciences, University of Chinese Academy of Sciences, Beijing, China}
\email{bhfu@math.ac.cn}
\urladdr{\href{http://www.math.ac.cn/people/fbh/}{http://www.math.ac.cn/people/fbh/}}

\address{Cenhao Li, School of Mathematics, Shandong University, Jinan 250100, China}
\email{cenhaoli@mail.sdu.edu.cn}

\address{Qifeng Li, School of Mathematics, Shandong University, Jinan 250100, China}
\email{qifengli@sdu.edu.cn}

\begin{document}

\begin{abstract}
We show that for every $n$ there is an integer $c(n)$ with the following property: if $X$ is a Fano $n$-fold and $H$ is a minimal rational component on $X$ whose general member is smooth, then the $c(n)$-th infinitesimal neighborhood of a general member of $H$ already determines its analytic neighborhood among reduced curves on Fano $n$-folds. Our argument combines the boundedness of Fano manifolds with Malgrange's uniform involutivity theorem. As a complementary result, we show that on a projective manifold, a general member of a minimal rational component is smooth as soon as the members through a general point form a positive-dimensional family.
\end{abstract}

\maketitle
\tableofcontents

\section{Introduction}

Let $A$ be a compact submanifold of a complex manifold $X$ with ideal
sheaf $\mathcal I_A$. Its $k$-th infinitesimal neighborhood is
$ (A/X)_k=(A,\OO_X/\mathcal I_A^{k+1})$. We say that two embeddings $A\subset X$ and $A'\subset X'$ have
\emph{equivalent analytic germs} and write
$(A/X)_{\an}\simeq(A'/X')_{\an}$, if some biholomorphism between
neighborhoods of $A$ and $A'$ sends biholomorhically $A$ onto $A'$. It
implies $(A/X)_k\simeq(A'/X')_k$ for every $k$. The finite
determination problem asks for the converse: is there a positive integer $k$ such
that an isomorphism $(A/X)_k\simeq(A'/X')_k$ could imply
$(A/X)_{\an}\simeq(A'/X')_{\an}$? 

Nirenberg and Spencer firstly studied this problem for submanifolds of
dimension greater than one with positive normal bundles. They proved
finite determination under a transverse-foliation hypothesis
\cite[Conjecture and Theorem~A, p.~135]{NirenbergSpencer1960}.
Griffiths obtained finite determination when $\dim A\geq3$ and
$N_{A/X}$ is sufficiently positive \cite[Theorem~II(i)]{Griffiths1966}.
More recently, Hwang considered free submanifolds \cite{Hwang2021}. Here
and below, $\operatorname{Douady}(X)$ denotes the space of compact
analytic subspaces of $X$.

\begin{definition}\label{def.free}
A compact submanifold $A\subset X$ is \emph{free} if $N_{A/X}$ is
globally generated and $\operatorname{Douady}(X)$ is smooth at $[A]$.
A \emph{free family} is a connected open subset
$\mathcal K\subset\operatorname{Douady}(X)$ consisting of free
submanifolds.
\end{definition}

If $A\simeq\PP^1$, global generation of $N_{A/X}$ implies
$H^1(A,N_{A/X})=0$, so the second condition in the definition is
automatic. Hwang asked the following question
\cite[Question~1.4]{Hwang2021}.

\begin{question}\label{question:single-submanifold}
Let $A\subset X$ be a free compact submanifold. Does there exist an
integer $\ell\geq1$ such that for every free compact submanifold
$A'\subset X'$,
\[
 (A/X)_\ell\simeq(A'/X')_\ell
 \quad\Longrightarrow\quad
 (A/X)_{\an}\simeq(A'/X')_{\an}\,?
\]
\end{question}

In general the answer is negative, even for $A\simeq\PP^1$
(cf. \cite[Example~5.7]{Hwang2021}). Hwang therefore compared finite
neighborhoods of universal families instead. Given a free family
$\mathcal K$, let $\mathcal U\subset\mathcal K\times X$ be its universal
family and set $\mathcal U_k=(\mathcal U/(\mathcal K\times X))_k$. We
call $N_{A/X}$ \emph{separating} if
\begin{equation}\label{eq:intro-separating}
 H^0(A,N_{A/X}\otimes\mathcal I_{x_1/A})\ne
 H^0(A,N_{A/X}\otimes\mathcal I_{x_2/A})
 \qquad(x_1,x_2\in A,\ x_1\ne x_2).
\end{equation}
Hwang proved the following result \cite[Theorem~7.1]{Hwang2021}.

\begin{theorem}[\cite{Hwang2021}] \label{thm-Hwang}
Let $\mathcal K\subset\operatorname{Douady}(X)$ be a free family
whose members have separating normal bundles. Then there exists an integer
$\ell(\mathcal K)\geq1$ with the following property. Let
$\mathcal K'\subset\operatorname{Douady}(X')$ be a free family with
$\dim X'=\dim X$ and let $\mathcal U'$ be its universal family.
Suppose that there are nonempty connected open subsets
$B\subset\mathcal K$ and $B'\subset\mathcal K'$ with a biholomorphism
$f\colon B\to B'$  and an isomorphism over $B$:
\[
 \mathcal U_{\ell(\mathcal K)}|_B\xrightarrow{\ \sim\ }
 f^*(\mathcal U'_{\ell(\mathcal K)}|_{B'}).
\]
Then some member of $\mathcal K$ and some member of
$\mathcal K'$ have equivalent analytic germs.
\end{theorem}

The order $\ell(\mathcal K)$ in Theorem \ref{thm-Hwang} depends on $\mathcal K$.
 Hwang asked whether it can be bounded in terms of $\dim\mathcal U$
\cite[Remark~7.5]{Hwang2021}. We give such a bound for algebraic free
families in Appendix~\ref{sec:free-families}. In our main theorem, by
contrast, an isomorphism between finite neighborhoods of a single pair
of curves suffices.

Consider a projective manifold $X$ of dimension $n$. Let
$\operatorname{RatCurves}^{\mathrm n}(X)$ be the  normalized space
of rational curves (\cite[II.2.11]{KollarRC}). A \emph{minimal rational
component} is an irreducible component $H$ of $\operatorname{RatCurves}^{\mathrm n}(X)$ such that the reduced subfamily $H_x$ of
curves through $x$ is proper and non-empty for general $x\in X$. A smooth rational curve
$C\subset X$ is \emph{standard} if
$ N_{C/X}\simeq
 \OO_{\PP^1}(1)^{\oplus p}\oplus
 \OO_{\PP^1}^{\oplus(n-1-p)}$ for some $p$.
If a general member $C$ of $H$ is smooth, then it is standard and
$p=\dim H_x=\deg N_{C/X}$ for general $x$ (see
Section~\ref{subsec:universal}). When $p>0$, the normal bundle of $C$ is
separating.

Here is the main result of this paper, which gives an answer to Question~\ref{question:single-submanifold} 
for smooth minimal rational curves, with a uniformly bounded order.

\begin{theorem}\label{thm:fano-target}\label{thm:main}
For every $n\geq1$ there is an integer $c(n)\geq1$ with the following
property. Let $X$ be a Fano $n$-fold and $H$ a minimal rational
component whose general member is smooth. There is a dense Zariski
 open subset $H^o\subset H$ of smooth standard curves, depending
only on $(X,H)$, such that for  every $[C]\in H^o$,
\[
 (C/X)_{c(n)}\simeq(C'/X')_{c(n)}
 \quad\Longleftrightarrow\quad
 (C/X)_{\an}\simeq(C'/X')_{\an}
\]
in each of the following cases.
\begin{enumerate}
\item $X'$ is a Fano $n$-fold and $C'\subset X'$ is any reduced closed
curve.
\item $X'$ is a complex manifold of dimension $n$ and
$H'\subset\operatorname{Douady}(X')$ is a free family of smooth
rational curves. Here the equivalence holds for every $[C']$ in a dense
 open subset ${H'}^o\subset H'$ with closed analytic complement,
which depends only on $(X',H')$.
\end{enumerate}
In \textup{(i)}, the isomorphism of finite neighborhoods may
alternatively be required to be algebraic. The same holds in
\textup{(ii)} when $X'$ is quasi-projective and $H'$ is the
analytification of an open subset of its Hilbert scheme. In that case
 ${H'}^o$ can be chosen Zariski open.
\end{theorem}

The case of $p=0$ is well-known, since in that case a smooth standard rational curve has
trivial normal bundle and hence a product neighborhood (see for example
Lemma~\ref{lem-universal}\textup{(iv)}) and its first infinitesimal
neighborhood already determines its analytic germ among embeddings of
reduced curves.

If $p \geq  1$, then the smoothness hypothesis in Theorem \ref{thm:main} is automatic, as shown by the following:
\begin{theorem}\label{thm:smoothness}
Let $H$ be a minimal rational component on a projective manifold $X$.
If $\dim H_x\geq1$ for general $x\in X$, then a general member of $H$
is a smooth rational curve.
\end{theorem}

For $\dim H_x\geq2$ this follows from \cite[Theorem~3.3(1)]{Kebekus}.
The case $\dim H_x=1$ was previously known only under the additional assumption
that $L\cdot C=2$ for some $L\in\operatorname{Pic}(X)$
(\cite[Theorem~3.3(2)]{Kebekus}).  The assumption $\dim H_x>0$ cannot be dropped,
as shown by the nodal rational curves in Example~\ref{ex:delpezzo-zero}.

Under the hypotheses of Corollary~\ref{cor:global}, the local equivalence in Theorem~\ref{thm:main} extends to the ambient manifolds. For $X\not\simeq\PP^n$, this follows from the Cartan--Fubini extension theorem (\cite{HwangMok2001}), in the form given in \cite[Theorem~9]{Mok2008}.

\begin{corollary}\label{cor:global}
Let $X$ be a Fano $n$-fold of Picard number one and $H$ a minimal
rational component such that $H_x$ is irreducible for general
$x\in X$. Then a general member of $H$ is smooth. Moreover, if an element $[C]$ in  the
dense Zariski  open subset $H^o$ in Theorem~\ref{thm:main}
satisfies $(C/X)_{c(n)}\simeq(C'/X')_{c(n)}$ for some minimal rational curve $[C']$ on a
 Fano $n$-fold $X'$ of Picard number one, then there exists a biholomorphism $X\to X'$
carries $C$ onto $C'$.
\end{corollary}

This strengthens the result of Hwang \cite[Theorem~1.8]{Hwang2021}. Corollary~\ref{cor:global} requires an isomorphism of finite
neighborhoods for a single pair of curves. Hwang's result assumes a biholomorphism
between connected open subsets of $H$ and $H'$ such that $(C/X)_\ell\simeq(C'/X')_\ell$ for each corresponding pair $([C], [C'])$ in $H\times H'$, where $\ell$ depends on $(X,H)$.
He also assumes that $H'_{x'}$ is irreducible for general $x'\in X'$
and obtains an isomorphism $X\cong X'$ inducing the given biholomorphism
of parameter spaces.

\medskip
\noindent\textbf{Sketch of the proof of Theorem~\ref{thm:main}.}
The case $p=0$ follows from the existence of
product neighborhoods. Assume $p>0$. The proof works in the following four steps.

\smallskip
\noindent\emph{(1) From finite neighborhoods to jets.}
Consider the universal family $K\xleftarrow{\rho}U\xrightarrow{\mu}X$ of smooth standard
curves in the corresponding Hilbert component. Define an ordered pair of algebraic tangent subbundles
$\sigma:=(\ker d\rho,\ker d\mu)$ on $U$ of ranks $1$ and $p$
respectively. 

Let $\eta\colon(C/X)_\ell\to(C'/X')_\ell$ be an isomorphism with
$\ell\geq1$. Then $C'$ is also smooth and standard. The normal
bundle of $C'$ has the same splitting as that of $C$. Let $\sigma'$ be the
corresponding pair on the universal family $U'$ near the fibers over $[C']$. By
Lemma~\ref{lem:transfer-continuation}\textup{(i)}, $\eta$ induces
an invertible $\ell$-jet $v$ between $U$ and $U'$ at corresponding
points $u$ and $u'$. This jet identifies the two pairs up to order $\ell-1$.
We write $R_\ell(\sigma,\sigma')$ for the equation of such jets.

The difficulty here is that $v$ is only a jet at one point.
In Hwang's theorem, the comparison of universal families already
provides a holomorphic section of $R_\ell(\sigma,\sigma')\to U$
near $u$. In our case, it is necessary to construct a holomorphic section
of a lower-order equation from one jet $v$.

\smallskip
\noindent\emph{(2) Malgrange's uniform theorem.}
Consider the equation $R_1(\sigma,\sigma)$ of local
automorphisms of $\sigma$. Since $U$ and $\sigma$ are algebraic,
this is an algebraic jet groupoid. We apply Malgrange's theorem in the
form of Theorem~\ref{thm:malgrange}. There are integers
$1\leq c\leq k\leq m_{\mathrm{alg}}(1,n+p)$ and a dense Zariski
open subset $V\subset U$ such that truncation induces a smooth
surjection
\[
 R_k(\sigma,\sigma)|_{V\times V}
 \longrightarrow\overline R_c|_{V\times V}
\]
onto an involutive equation. The integer
\[
 r:=\max_{1\leq q\leq n-1}m_{\mathrm{alg}}(1,n+q)
\]
depends only on $n$ and satisfies $k\leq r$.
The uniformity here is essential for our purpose.

\smallskip
\noindent\emph{(3) From one jet to a holomorphic section.}
The $r$-jets of the two tangent subbundles define a morphism of
$(r+1)$-frames  
\[
 q_{r,\sigma}\colon P_{r+1}(U)\longrightarrow\PP(E_{r,p}),
\]
where the projective space depends only on $n,p$ and $r$
(section~\ref{subsec:distribution-frames}). Let $q_{r,\sigma'}$ be the
corresponding map for $\sigma'$. Two frames $\theta,\theta'$
have the same image under $q_{r,\sigma}$ and $q_{r,\sigma'}$ precisely when
$\theta'\circ\theta^{-1}$ belongs to $R_{r+1}(\sigma,\sigma')$.
Thus we can study the equation $R_{r+1}(\sigma,\sigma')$ via the images of $q_{r,\sigma}$ and $q_{r,\sigma'}$ in $\PP(E_{r,p})$.

Let $\mathcal Z$ be the closure of the image of $q_{r,\sigma}$.
By the boundedness of Fano manifolds and the boundedness of
the anticanonical degrees of standard curves, the pairs $(U,\sigma)$
fall into finitely many algebraic families
(Lemma~\ref{lem:full-bounded-families}). Lemma~\ref{lem:frame-images}
then shows that the ideal sheaf of $\mathcal Z$
is generated by equations of degree at most $e$, where $e$
depends only on $n$. The same lemma gives a dense open subset
of $U$ over which $q_{r,\sigma}$ is smooth as a morphism to $\mathcal Z$.

Suppose now that $\ell=r+m$. The jet $v$ implies that, for every
degree-$e$ equation $P$ of $\mathcal Z$, the pullback $q^*_{r,\sigma'}P$
vanishes to order at least $m$ at frames over $u'$
(see \eqref{eq:jet-evaluation-order} and the proof of
Proposition~\ref{prop:one-sided-jets}). What we need is to upgrade
this finite-order vanishing to the vanishing of $q^*_{r,\sigma'}P$ as a germ.

In case (ii) of Theorem \ref{thm:main}, we deal with an analytic comparison family.
Note that an element
of a finite-dimensional space of holomorphic sections
is determined by its jet of bounded order at a general point
(Lemmas~\ref{lem:finite-sections} and~\ref{lem:target-regularity}).
Applied to the pullbacks of all elements of
$H^0(\PP(E_{r,p}),\OO(e))$, this gives a bound on $m$
depending only on $n$, together with an open subset of $U'$ depending
only on the comparison family. 

In case (i) of Theorem \ref{thm:main}, the manifold $X'$ is Fano. 
By Lemma~\ref{lem:full-bounded-families}, Fano $n$-folds
and smooth standard rational curves on them form finitely
many algebraic families. By Lemma~\ref{lem:uniform-sections},
the vanishing orders of the pullbacks $q_{r,\sigma'}^*P$
at frames where their germs are nonzero are uniformly bounded.
In particular, no genericity assumption on $C'$ is needed.

In both cases, for  $m$ sufficiently large, $q_{r,\sigma'}$ takes values in
$\mathcal Z$ near a frame over $u'$. 
Since $q_{r,\sigma}$ is smooth over
$\mathcal Z$, a local section of the frame bundle of $U'$ can be
lifted to the frame bundle of $U$. Comparing the two families of
frames gives a holomorphic section
\[
 f\colon O\longrightarrow R_{k+1}(\sigma,\sigma')
\]
on a neighborhood $O$ of $u$ (Proposition~\ref{prop:one-sided-jets}).
Taking $m\geq2$ lets us prescribe the first-order data
of the lift. Then the map $\mathsf t\circ f\colon O\to U'$
is a local biholomorphism.

\smallskip
\noindent\emph{(4) From the section to an analytic equivalence.}
The section $f$ need not be the family of jets of an actual map.
However, composing with its values transports the projected
equation $\overline R_c$ to an equation describing the equivalences
between $\sigma$ and $\sigma'$. The extra order in $f$, which takes
values in $R_{k+1}(\sigma,\sigma')$ rather than
$R_k(\sigma,\sigma')$, is used to identify the first
prolongations of the two equations. Their characteristic
modules are identified too. Hence the transported equation $\overline R_c$
is involutive. 
Proposition~\ref{prop:transport} and Lemma~\ref{lem:analytic-existence} then give a local
biholomorphism $g\colon(U,u)\to(U',u')$ with $g^*\sigma'=\sigma$.

Since $p>0$, the normal bundles of $C$ and $C'$
are separating. We can apply Hwang's continuation theorem
\cite[Proposition~3.3]{Hwang2019} to extend the local equivalence
along the compact fiber of $\rho$. It follows that
$(C/X)_{\an}\simeq(C'/X')_{\an}$.

\smallskip
The argument above depends on suitable choices of $u$ and $u'$,
which we now make explicit.
Let $V$ be the intersection of the open subsets of $U$ given by
Theorem~\ref{thm:malgrange} and Lemma~\ref{lem:frame-images}.
The curves whose fibers meet $V$ form a dense Zariski open subset
of $K$, which corresponds to $H^o$ under the classifying map
to the Hilbert scheme.
Similarly, for an analytic comparison family, we take the image
under $\rho'$ of the open subset given by
Lemma~\ref{lem:target-regularity}. Each of these open subsets is
constructed without reference to the other family. Since the
fibers are isomorphic to $\PP^1$, once the isomorphism $\eta$ is
given we can choose corresponding points $u$ and $u'$ in these
open subsets.

Finally, the order $c(n)=r(n)+m(n)$ comes from two distinct
bounds. Malgrange's theorem bounds the prolongation order $r(n)$,
while the boundedness of the projective images of the frame
maps and the two vanishing results bound $m(n)$. The details
of these choices are given in section~\ref{sec:bounded}.
\vspace{0.4 cm}

Theorem~\ref{thm:smoothness} has a separate and geometric proof. Suppose that a
general member is singular and  $p=\dim H_x>0$. Over the locus $H^{\mathrm{st}}$ of standard curves, the
ordered pairs of distinct points of the normalization that have the same
image form a finite correspondence. 
The normal bundle of a standard
normalization has no nonzero section vanishing at two distinct points.
Hence the map from this correspondence to $X$ is unramified. By
dimension counting, we have $p\leq 1$. When $p=1$, the two points define
sections $\mathbf a,\mathbf b$ of a ruled surface over a complete curve.
The positive part $\OO(2)\oplus\OO(1)$ of the pulled-back tangent bundle
extends over the surface. It gives a rank-two bundle $\mathcal P$ along
both sections. Intersection numbers on the surface yield
\[
 4\,\mathbf a\cdot\mathbf b
 \leq\deg\det\mathcal P
 \leq3\,\mathbf a\cdot\mathbf b.
\]
This is impossible because $\mathbf a\cdot\mathbf b>0$.

For Corollary~\ref{cor:global}, the local equivalence sends the
variety of minimal rational tangents (VMRT) of $X$ into that of $X'$.
 Since $H_x$ is irreducible for general $x\in X$, this inclusion is extended from
a local family to the full VMRT. Then the isomorphism $X\cong X'$ follows from
the Cartan--Fubini extension theorem. 
The linear case
reduces to projective space.

Here is the organization of this paper.
In section~\ref{sec:curves}, we recall basic properties of free/minimal rational curves and
their universal families, then we  prove Theorem~\ref{thm:smoothness} on the smoothness of  general minimal rational curves. Section~\ref{sec:finite}
develops the necessary results on jets and differential
equations, using Malgrange's uniform theorem. In
section~\ref{sec:frames}, we then establish a criterion for
analytic equivalence from finite jets. In
section~\ref{sec:bounded}, we use the boundedness of Fano
manifolds to prove the main theorem and to deduce the global
extension corollary. Finally, appendix~\ref{sec:free-families}
gives a uniform bound in Theorem \ref{thm-Hwang} for algebraic free
families of compact submanifolds.

\medskip
\noindent\textbf{Acknowledgements.}
B.\ Fu was supported by the National Key Research and Development
Program of China (No.\ 2025YFA1017302). Q. Li was supported by the
National Key Research and Development Program of China
(No.\ 2025YFA1017302), the National Natural Science Foundation of China
(No.\ 12571043) and the Natural Science Foundation of Shandong
Province (No.\ ZR2025QA08).

\noindent\textbf{AI usage statement.}
ChatGPT was used extensively in this work. In June 2026 we had the idea to use Morimoto's theory \cite{Morimoto1983} and the boundedness of 
Fano manifolds to prove the main theorem, which had been effectively carried out in September. Then ChatGPT suggested the idea to use Malgrange's uniform involutivity theorem  \cite{Malgrange2017}, which led to a considerable simplification of our proof. We also used ChatGPT throughout the writing and revision of the manuscript.

\section{Smoothness of general minimal rational curves}\label{sec:curves}

\subsection{Free rational curves}

Let $X$ be an $n$-dimensional complex manifold. A \emph{smooth rational
curve} in $X$ is a closed submanifold $C\subset X$ isomorphic to $\PP^1$, which is called  \emph{free} if $N_{C/X}$ is globally generated.
This coincides with Definition \ref{def.free}, since the smoothness of
$\operatorname{Douady}(X)$  at $[C]$ follows from $H^1(C,N_{C/X})=0$.
 A \emph{free family of smooth rational curves} is a
connected open subset of $\operatorname{Douady}(X)$ whose members are all
free smooth rational curves. More generally, a morphism
$f\colon\PP^1\to X$ is called \emph{free} if $f^*T_X$ is 
globally generated. If $f$ is an embedding, this agrees with freeness of its
image.

Let $\rho\colon U\to H$ be a smooth family of curves over a complex
manifold $H$ and $\mu\colon U\to X$ a morphism. For $h\in H$, denote
$U_h:=\rho^{-1}(h)$, $f_h:=\mu|_{U_h}$ and $C_h:=f_h(U_h)$. Assume that
$f_h$ is immersive (i.e. $df_h\colon T_{U_h}\to f_h^*T_X$ is
injective on every fiber), then $N_{f_h}:=f_h^*T_X/df_h(T_{U_h})$ is a
vector bundle on $U_h$. For $u\in U_h$, let
$\pr_u\colon T_{f_h(u)}X\to(N_{f_h})_u$ be the natural quotient map at $u$.
On $T_{U_h}=\ker d\rho$, the differential $d\mu$ restricts to $df_h$, so
the composite
\[
 T_U|_{U_h}\xrightarrow{\,d\mu\,}f_h^*T_X\to N_{f_h}
\]
vanishes on $\ker d\rho$ and therefore factors through
$d\rho\colon T_U|_{U_h}\to T_hH\otimes\OO_{U_h}$. The induced map
$T_hH\otimes\OO_{U_h}\to N_{f_h}$ defines the \emph{characteristic map}
$\chi_h\colon T_hH\to H^0(U_h,N_{f_h})$ on global sections. This is the characteristic map of the family of morphisms
(\cite[\S~1, formulas~(1.3)--(1.4) and Proposition~1.3]{Horikawa1973}), which is
determined by
\begin{equation}\label{eq:standard-normal-evaluation}
 \chi_h\bigl(d\rho_u(\xi)\bigr)(u)=\pr_u\bigl(d\mu_u(\xi)\bigr)
 \qquad\text{for all }u\in U_h,\ \xi\in T_uU.
\end{equation}

\begin{lemma}\label{lem-universal}
Let $\mathcal M\subset\operatorname{Douady}(X)$ be a connected open subset
parametrizing free smooth rational curves, with universal family
$\mathcal M\xleftarrow{\ \rho\ }U\xrightarrow{\ \mu\ }X$. Then the following hold:
\begin{enumerate}

\item For every $h\in\mathcal M$, the characteristic map
\[
 \chi_h\colon T_h\mathcal M\xrightarrow{\ \sim\ } H^0(U_h,N_{f_h})
\]
is the identification of the tangent space with normal sections
given by infinitesimal normal displacement.

\item If $X$ is quasi-projective, then near $[C_h]$ the analytification of the
Hilbert universal family is isomorphic to the Douady universal family near $h$,
and the isomorphism respects the projection and evaluation maps.

\item The evaluation map $\mu$ is a submersion with fibers of dimension
$p:=\dim U-n$. Write $D_\rho:=\ker d\rho$ and $D_\mu:=\ker d\mu$ inside $T_U$.
Then $D_\rho\cap D_\mu=0$, and for every $u\in U$ with $h:=\rho(u)$ we have
\[
 \chi_h\bigl(d\rho_u(D_{\mu,u})\bigr)=H^0\bigl(U_h,N_{f_h}(-u)\bigr)
 \subset H^0(U_h,N_{f_h}).
\]

\item If $p=0$, the analytic germ $(C_h/X)_{\an}$ of $X$ along $C_h$ is
isomorphic to the germ of $\PP^1\times\{0\}$ in $\PP^1\times\C^{n-1}$.
\end{enumerate}
\end{lemma}

\begin{proof}
The conclusions in this lemma are already known in deformation theory of rational curves.
For \textup{(i)}, see \cite[\S~9, no.~1, Remark~3, pp.~77--78]{Douady1966}
for the tangent-space identification and
\cite[\S~1, formulas~(1.3)--(1.4)]{Horikawa1973}
for the description of the characteristic map by normal displacement.
For \textup{(ii)}, apply \cite[Proposition~5.3]{Simpson1994}
to quotients of the structure sheaf of a projective closure of $X$
and restrict to the open locus of subschemes contained in $X$.
For the submersivity of $\mu$ and the equality $D_\rho\cap D_\mu=0$
in \textup{(iii)}, see \cite[Definitions~1.2 and~7.2]{Hwang2021}.
The displayed identity in \textup{(iii)} follows from \textup{(i)}
and \eqref{eq:standard-normal-evaluation}.
For \textup{(iv)}, see \cite[\S~1, paragraph preceding Theorem~1.8]{Hwang2021},
since $p=0$ and global generation imply that $N_{C_h/X}$ is trivial.
\end{proof}

\subsection{Minimal rational curves}\label{subsec:universal}

Let $X$ be a uniruled projective manifold of dimension $n$, and let
$\operatorname{RatCurves}^{\mathrm n}(X)$ be the normalization of the
space of rational curves on $X$ (\cite[II.2.11]{KollarRC}). Every
irreducible component $H$ of $\operatorname{RatCurves}^{\mathrm n}(X)$
is a normal quasi-projective variety with a quasi-finite morphism to the
Chow variety of $X$. It carries a universal family
$H\xleftarrow{\rho}U\xrightarrow{\mu}X$, where $\rho$ is a
$\PP^1$-bundle \cite[II.2.11--12 and II.2.15]{KollarRC}. For $x\in X$ we
write $U_x:=\mu^{-1}(x)$ and $H_x:=\rho(U_x)$. The component $H$ is called a
\emph{minimal rational component} if $H_x$ is nonempty and proper for a
general point $x\in X$. In particular $\mu$ is dominant in this case. From now on we
fix a minimal rational component $H$, and the curves it parametrizes are
called minimal rational curves.

For $h\in H$ we write $U_h:=\rho^{-1}(h)$, $f_h:=\mu|_{U_h}$ and
$C_h:=f_h(U_h)_{\red}$, so that $f_h$ is the normalization of $C_h$. Let
$g=(\rho,\mu)\colon U\to H\times X$. Since $\rho$ is proper and
$H\times X\to H$ is separated, $g$ is proper. Its fibers
$g^{-1}(h,x)=f_h^{-1}(x)$ are finite because $f_h$ is nonconstant, so
$g$ is finite. In particular, $\rho$ restricts to a finite surjection
$\mu^{-1}(x)_{\red}\to H_x$ for every $x\in X$.

If $f_h$ is free, then $H$ is smooth at $h$ and $\mu$ is smooth along
$U_h$ (\cite[II.1.7, II.2.15 and II.3.5.4]{KollarRC}). By \cite[II.3.2]{KollarRC}, 
freeness is an open condition, so the nonfree locus of $H$ is closed.
The image in $X$ of its inverse image in $U$ is constructible and does
not contain a very general point of $X$ (\cite[II.3.11]{KollarRC}). Hence
its closure $Z\subsetneq X$ is a proper closed subset. For
$x\in X\setminus Z$, every member of $H_x$ has free normalization.
For general $x\in X\setminus Z$, $H_x$ is projective by minimality. Now
$\mu^{-1}(x)$ is smooth, and it is a union of points of fibers $U_h$ along
which $\mu$ is smooth. It is finite over $H_x$, hence projective, and of
pure dimension $p:=\dim U-n$. It follows that $\dim H=n+p-1$.
For a general point $x\in X$, the finite morphism
$ \rho_x\colon U_x\longrightarrow H_x$
is the normalization of the reduced variety $H_x$
by \cite[II.2.11]{KollarRC}.

Now we recall the notion of the variety of minimal rational tangents (VMRT) of
$H$. If $f_{\rho(u)}$ is immersive at $u\in U$, the tangent
direction of the curve at $u$ gives a point
\[
  \tau(u)=[df_{\rho(u)}(T_uU_{\rho(u)})]\in\mathbb{P}(T_{\mu(u)}X).
\]
Let $\mathcal C\subset\mathbb{P}(T_X)$ be the reduced closure of the
image of $\tau$ and $\mathcal C_x$  its fiber over $x$. We
call $\mathcal C$ the total VMRT and $\mathcal C_x$ the VMRT at $x$.
For general $x\in X$, \cite[Theorem~3.4]{Kebekus} and
\cite[Theorem~1]{HwangMok2004} show that $\tau$ restricts to a
finite birational morphism
\[
  \tau_x\colon U_x\longrightarrow \mathcal C_x\subset\mathbb{P}(T_xX).
\]
As $U_x$ is smooth, $\tau_x$ is the normalization of $\mathcal C_x$.
It follows that $\mathcal C_x$ is projective of pure dimension $p$,
and irreducible whenever $H_x$ is. As $U$ is irreducible, $\mathcal C$ is
irreducible of dimension $n+p$.

We call $f_h$ \emph{standard} if
\begin{equation}\label{eq:standard}
 f_h^*T_X\simeq\OO_{\PP^1}(2)\oplus\OO_{\PP^1}(1)^{\oplus p}
                 \oplus\OO_{\PP^1}^{\oplus(n-1-p)}.
\end{equation}
By \cite[Corollary~IV.2.9]{KollarRC}, \eqref{eq:standard} is the generic
splitting type of $f_h^*T_X$. By semicontinuity of the splitting type,
the locus $H^{\mathrm{st}}\subset H$ of standard curves is Zariski open.

Now let $h\in H^{\mathrm{st}}$, then the map $df_h\colon T_{U_h}\simeq\OO(2)\to f_h^*T_X$ is an
isomorphism onto the summand $\OO(2)$. In particular $f_h$ is immersive, and
\[
 N_{f_h}:=f_h^*T_X/df_h(T_{U_h})\simeq
 \OO(1)^{\oplus p}\oplus\OO^{\oplus(n-1-p)}.
\]
Moreover, $T_hH$ is the quotient of $H^0(U_h,f_h^*T_X)$ by the
infinitesimal reparametrizations
(\cite[II.1.7, II.2.15 and II.3.4]{KollarRC}). Under this description, the
map $\chi_h$ of \eqref{eq:standard-normal-evaluation} is the map induced
by the normal sequence,
\[
 \chi_h\colon T_hH=\frac{H^0(U_h,f_h^*T_X)}{df_h\,H^0(U_h,T_{U_h})}
 \longrightarrow H^0(U_h,N_{f_h}),
\]
which is an isomorphism because $H^1(U_h,T_{U_h})=0$.

Let $H^{\mathrm{emb}}\subset H^{\mathrm{st}}$ be the locus of members
whose image is smooth. Since $f_h$ is the normalization map, $C_h$ is smooth exactly when $f_h$ is a closed immersion.
Now $H^{\mathrm{emb}}$ is
Zariski open in $H^{\mathrm{st}}$, and $g=(\rho,\mu)$ restricts to a
closed immersion
$  \rho^{-1}(H^{\mathrm{emb}})  \hookrightarrow H^{\mathrm{emb}}\times X.$
Since $\rho$ is flat, this closed immersion defines a classifying
morphism $\kappa\colon H^{\mathrm{emb}}\to\operatorname{Hilb}(X)$.

Now fix $h\in H^{\mathrm{emb}}$. Under the identification
$N_{f_h}=N_{C_h/X}$, the differential $d\kappa_h$ corresponds to
$\chi_h$, which is an isomorphism. Moreover, $H^{\mathrm{emb}}$ is
smooth at $h$ because $f_h$ is free, and $\operatorname{Hilb}(X)$ is
smooth at $[C_h]$ because $H^1(C_h,N_{C_h/X})=0$. It follows that
$\kappa$ is \'etale. Analytically, this means that after shrinking to small enough
neighbourhoods of $h$ and $[C_h]$, the morphism $\kappa$ matches the
normalized family with the Hilbert family. By
Lemma~\ref{lem-universal}\textup{(ii)}, it matches the normalized
family with the Douady family as well.
\subsection{Smoothness of a general member}\label{sec:smoothness}

Set $U^{\mathrm{st}}:=\rho^{-1}(H^{\mathrm{st}})$ and consider the locus $D^{\mathrm{ord}}:=(U^{\mathrm{st}}\times_{H^{\mathrm{st}}\times X} U^{\mathrm{st}})\setminus\Delta$, where $\Delta$ denotes the diagonal.  In other words,
\[
 D^{\mathrm{ord}}=\{ (u_1, u_2) | u_1 \neq u_2,
\rho(u_1)=\rho(u_2)=:h \ \text{and} \ f_h(u_1)=f_h(u_2) \},
\]
Let
$\pi_1,\pi_2\colon D^{\mathrm{ord}}\to U^{\mathrm{st}}$ be the two
projections and let $\varepsilon:=\mu\pi_1=\mu\pi_2:D^{\mathrm{ord}}\to X$.

\begin{lemma}\label{lem:ordered-pairs}
\leavevmode
\begin{enumerate}
\item The morphism $D^{\mathrm{ord}}\to H^{\mathrm{st}}$,
$(u_1,u_2)\mapsto\rho(u_1)=\rho(u_2)$, is finite, and its image is the
locus of singular members of $H^{\mathrm{st}}$.

\item The morphism $\varepsilon\colon D^{\mathrm{ord}}\to X$,
$(u_1,u_2)\mapsto f_h(u_1)=f_h(u_2)$, is unramified.
\end{enumerate}
\end{lemma}

\begin{proof}
(i) Note that the natural morphism
$U^{\mathrm{st}}\times_{H^{\mathrm{st}}\times X}U^{\mathrm{st}}
\to U^{\mathrm{st}}\times_{H^{\mathrm{st}}}U^{\mathrm{st}}$
is a closed immersion and both fiber products are  proper over
$H^{\mathrm{st}}$ as $\rho$ is proper.
We now show that $(\rho,\mu)|_{U^{\mathrm{st}}}$ is unramified. Let
$u\in U_h$ and  $\xi\in\ker d(\rho,\mu)_u$. As $d\rho_u(\xi)=0$,
the vector $\xi$ lies in $T_uU_h$. On $T_uU_h$ the differential
$d\mu_u$ equals $df_h$, and $d\mu_u(\xi)=0$. Since $f_h$ is immersive, we get $\xi=0$. Hence
$(\rho,\mu)|_{U^{\mathrm{st}}}$ is unramified
(see \cite[Tag~02GF]{StacksProject}). Then the diagonal $\Delta$ is open in
$U^{\mathrm{st}}\times_{H^{\mathrm{st}}\times X}U^{\mathrm{st}}$
by \cite[Tag~02GE]{StacksProject}, which is also closed, because
$(\rho,\mu)|_{U^{\mathrm{st}}}$ is separated  as $\rho$ is proper and $X$ is
separated. Therefore its complement $D^{\mathrm{ord}}$ is open and closed in
$U^{\mathrm{st}}\times_{H^{\mathrm{st}}\times X}U^{\mathrm{st}}$. In
particular $D^{\mathrm{ord}}$ is proper over $H^{\mathrm{st}}$.

For a fixed $h \in H$, the normalization $f_h\colon U_h\to C_h$ is an
isomorphism away from finitely many points of $C_h$, and each of these
points has finitely many preimages. So only finitely many ordered pairs
of distinct points of $U_h$ have the same image, and the fibers of
$D^{\mathrm{ord}}\to H^{\mathrm{st}}$ are finite. This morphism is proper
and quasi-finite, hence finite.

Now  we identify the image. If $C_h$ is smooth, then
$f_h\colon U_h\to C_h$ is an isomorphism, so
$(D^{\mathrm{ord}})_h=\varnothing$. Conversely, suppose
$(D^{\mathrm{ord}})_h=\varnothing$. The diagonal
\[
 \Delta_h\colon U_h\longrightarrow U_h\times_XU_h
\]
is an open immersion as it is a base change of $\Delta$. 
Since $(D^{\mathrm{ord}})_h$ is empty, the map $\Delta_h$ is a surjection and thus an isomorphism.
Hence, $f_h$ is a
closed immersion and its image $C_h\simeq U_h$ is smooth. Then the
image of $D^{\mathrm{ord}}\to H^{\mathrm{st}}$ is exactly the locus of
singular members.

(ii) Let $z:=(u_1,u_2)\in D^{\mathrm{ord}}$ be a point lying over
$h\in H^{\mathrm{st}}$ and let $y:=\varepsilon(z)$. A tangent vector
$\xi\in T_zD^{\mathrm{ord}}$ is determined by its components
$\xi_i:=d\pi_i(\xi)\in T_{u_i}U^{\mathrm{st}}$. The fiber product
structure of $D^{\rm ord}$ gives
\[
 d\rho_{u_1}(\xi_1)=d\rho_{u_2}(\xi_2),
 \qquad
 d\mu_{u_1}(\xi_1)=d\mu_{u_2}(\xi_2)=d\varepsilon_z(\xi).
\]
Suppose $\xi\in\ker d\varepsilon_z$. Denote $v:=d\rho_{u_i}(\xi_i)\in T_hH$. Let $s:=\chi_h(v)\in H^0(U_h,N_{f_h})$ be the section that corresponds
to $v$ under the isomorphism $\chi_h$.
 By \eqref{eq:standard-normal-evaluation}, the value
of $s$ at $u_i$ is the normal component of the evaluation. In particular,
\[
 s(u_i)=\operatorname{pr}_{u_i}\bigl(d\mu_{u_i}(\xi_i)\bigr)
 =\operatorname{pr}_{u_i}\bigl(d\varepsilon_z(\xi)\bigr)=0 \mbox{ for } i=1,2.
\]
Hence $s\in H^0\bigl(U_h,N_{f_h}(-u_1-u_2)\bigr)$. Note that
\[
 N_{f_h}(-u_1-u_2)\simeq
 \mathcal{O}(-1)^{\oplus p}\oplus\mathcal{O}(-2)^{\oplus(n-1-p)}.
\]
It has no nonzero global sections, implying $s=0$. Then $v=0$ as
$\chi_h$ is an isomorphism.
Hence $d\rho_{u_i}(\xi_i)=0$ and  $\xi_i\in T_{u_i}U_h$. On
$T_{u_i}U_h$ the differential $d\mu_{u_i}$ equals $df_h$, and
$d\mu_{u_i}(\xi_i)=d\varepsilon_z(\xi)=0$. As $f_h$ is immersive, we get
$\xi_1=\xi_2=0$ and $\xi=0$.

We have shown that $\ker d\varepsilon_z=0$ at every closed point $z$. Thus $\Omega_{D^{\mathrm{ord}}/X}\otimes\kappa(z)=0$
at every closed point $z$. Since $D^{\mathrm{ord}}$ is of finite type
over $\mathbb{C}$, the sheaf $\Omega_{D^{\mathrm{ord}}/X}$ is coherent.
By Nakayama's lemma, its stalk at every closed point is zero, so its
support is a closed subset that contains no closed point. Hence the support
is empty, i.e. $\Omega_{D^{\mathrm{ord}}/X}=0$. Then $\varepsilon$ is
unramified by \cite[Tag~02GF]{StacksProject}.
\end{proof}

Since $\varepsilon$ is unramified by
Lemma~\ref{lem:ordered-pairs}\textup{(ii)}, it is quasi-finite, so
$\dim D^{\mathrm{ord}}\leq\dim X=n$. 
By Lemma~\ref{lem:ordered-pairs}\textup{(i)}, the locus in $H^{\mathrm{st}}$
parametrizing singular curves is the image of the finite morphism
$D^{\mathrm{ord}}\to H^{\mathrm{st}}$, so it also has dimension at most
$n$. Therefore, if a general member of $H$ were singular, we would have
$n+p-1=\dim H\leq n$, i.e. $p\leq1$. This gives another proof of
Theorem~\ref{thm:smoothness} in the case $p\geq2$, which initially follows
from \cite[Theorem~3.3(1)]{Kebekus}.

To complete the proof of Theorem~\ref{thm:smoothness}, we assume from now
on that $p=1$ and that a general member of $H$ is singular to derive
a contradiction. By Lemma~\ref{lem:ordered-pairs}\textup{(i)}, the
morphism $D^{\mathrm{ord}}\to H^{\mathrm{st}}$ is then surjective. Let
$\widetilde D$ be a reduced irreducible component of $D^{\mathrm{ord}}$
dominating $H^{\mathrm{st}}$. After replacing $H^{\mathrm{st}}$ by a
dense open subset $H^{\mathrm{et}}$ and $\widetilde D$ by its preimage,
we may assume that $g_D\colon\widetilde D\to H^{\mathrm{et}}$ is a finite
\'etale surjective morphism. We denote the restrictions of $\pi_1,\pi_2$
and $\varepsilon$ to $\widetilde D$ by the same symbols, so that for every
$\tilde d\in\widetilde D$
\[
 \rho\pi_1=\rho\pi_2=g_D: \widetilde{D}\rightarrow H^{\mathrm{et}}\qquad
 \mu\pi_1=\mu\pi_2=\varepsilon: \widetilde{D}\rightarrow X,\qquad
 \pi_1(\tilde d)\neq\pi_2(\tilde d).
\]
Since $g_D$ is \'etale and $\dim H^{\mathrm{et}}=n+p-1=n$, the variety
$\widetilde D$ is smooth of dimension $n$, as is $X$. Hence
$\varepsilon\colon\widetilde D\to X$ is a morphism between smooth
varieties of the same dimension, and it is unramified by
Lemma~\ref{lem:ordered-pairs}\textup{(ii)}, so it is \'etale. In
particular, $\varepsilon^{-1}(x)$ is finite for every $x\in X$.

\begin{lemma}\label{lem:three-sections}
For a general point $x\in X$ there exist a smooth connected projective
curve $T$ and a nonconstant morphism $\beta\colon T\to H$ such that the
family
\[
 \varrho\colon\Sigma:=U\times_HT\longrightarrow T,\qquad
 \mu_\Sigma\colon\Sigma\longrightarrow X
\]
has the following properties.
\begin{enumerate}
\item There are three sections
$\mathbf{s}_x,\mathbf{a},\mathbf{b}\colon T\to\Sigma$, pairwise distinct
at a general point of $T$, such that
$ \mu_\Sigma(\mathbf{s}_x(T))=x$ and  $\mu_\Sigma\circ\mathbf{a}=\mu_\Sigma\circ\mathbf{b}.$

\item The surface $\Sigma$ is smooth and projective. For $t\in T$, let $\Sigma_t:=\varrho^{-1}(t)$. Then  the map $\mu_\Sigma|_{\Sigma_t}\colon\Sigma_t\simeq\mathbb{P}^1\to X$ is free for every
$t \in T$. It is standard for general $t\in T$.

\item $\dim\mu_\Sigma(\Sigma)=2$.
\end{enumerate}
\end{lemma}

\begin{proof}
\textup{(i)} Choose a general point $x\in X$ such that $\mu^{-1}(x)$ is a
smooth projective curve, every $f_h$ with $h\in H_x$ is free, and
$\mu^{-1}(x)\cap\rho^{-1}(H\setminus H^{\mathrm{et}})$ is finite. The
last condition holds for general $x$ because
$\dim\rho^{-1}(H\setminus H^{\mathrm{et}})\leq n$. Let $T_0$ be a
connected component of $\mu^{-1}(x)$. Then
$T_0^\circ:=T_0\cap\rho^{-1}(H^{\mathrm{et}})$ is a dense open subset of
$T_0$. Moreover, $\rho|_{T_0}$ is nonconstant, since the morphism
$\mu^{-1}(x)\to H_x$ is finite.

Let $T^\circ$ be a connected component of
$T_0^\circ\times_{H^{\mathrm{et}}}\widetilde D$, which is a finite
\'etale surjective cover of $T_0^\circ$. Let $T$ be the normalization of
$T_0$ in the function field $\mathbb{C}(T^\circ)$. Then $T$ is a smooth
connected projective curve with a finite surjective morphism
$\gamma\colon T\to T_0$, and  $T^\circ$ is a dense open
subset of $T$. Let $j\colon T\xrightarrow{\ \gamma\ }T_0\subset U$,
$\beta:=\rho\circ j$, and $\Sigma:=U\times_HT$. The section
$\mathbf{s}_x:=(j,\mathrm{id}_T)$ satisfies
$\mu_\Sigma\circ\mathbf{s}_x=x$.

Let $\delta_T\colon T^\circ\to\widetilde D$ denote the projection. We
define two further sections over $T^\circ$ by
\[
 \mathbf{a}:=(\pi_1\circ\delta_T,\ \mathrm{id}_{T^\circ}),\qquad
 \mathbf{b}:=(\pi_2\circ\delta_T,\ \mathrm{id}_{T^\circ}).
\]
As $\Sigma\to T$ is proper and $T$ is a smooth curve, both extend to
sections over all of $T$. The two morphisms $\mu_\Sigma \circ \mathbf{a}$ and  $\mu_\Sigma \circ \mathbf{b}$ agree on $T^\circ$, hence on
$T$. By construction, $\mathbf{a}$ and
$\mathbf{b}$ are distinct on $T^\circ$. Suppose that one of them
coincides with $\mathbf{s}_x$ on $T^\circ$. Then
$\varepsilon\circ\delta_T=x$, so $\delta_T(T^\circ)$ lies in the
finite set $\varepsilon^{-1}(x)$ which implies that $\delta_T$ is constant. This
contradicts  that $\beta|_{T^\circ}=g_D\circ\delta_T$ is
nonconstant, which proves \textup{(i)}.

\textup{(ii)} The morphism $\Sigma\to T$ is smooth with fibers
$\mathbb{P}^1$, and $\mathcal{O}_\Sigma(\mathbf{s}_x(T))$ has degree one
on the fibers. Taking direct images identifies $\Sigma$ with a projective
bundle over $T$, so in particular $\Sigma$ is smooth and projective.
Since $\beta(T)\subset H_x$, we have
$\mu_\Sigma|_{\Sigma_t}=f_{\beta(t)}$, which is free for every $t\in T$
and standard for $t\in T^\circ$.

\textup{(iii)} Suppose that $\mu_\Sigma(\Sigma)$ is a curve. As
$\Sigma$ is irreducible and the restriction
$\mu_\Sigma|_{\Sigma_t}$ is nonconstant for every $t\in T$, the reduced image of each
$\Sigma_t$ equals $\mu_\Sigma(\Sigma)_{\mathrm{red}}$. Hence the
composite $T\to H\to\operatorname{Chow}(X)$ is constant. The morphism
$\operatorname{RatCurves}^{\mathrm{n}}(X)\to\operatorname{Chow}(X)$ has
finite fibers by \cite[II.2.11]{KollarRC} and $T$ is connected, so
$\beta\colon T\to H$ is constant, a contradiction.
\end{proof}

From now on we fix $\varrho\colon\Sigma\to T$ and the sections
$\mathbf{s}_x,\mathbf{a},\mathbf{b}$ as in
Lemma~\ref{lem:three-sections}. Denote by
\[
 \mathcal{E}:=\mu_\Sigma^*T_X,\qquad
 \mu_t:=\mu_\Sigma|_{\Sigma_t},\qquad
 \varepsilon_T:=\mu_\Sigma\circ\mathbf{a}=\mu_\Sigma\circ\mathbf{b}
 \colon T\to X.
\]
For a vector bundle on $\Sigma$, the subscript $t$ denotes its
restriction to $\Sigma_t$. Each $\mathcal{E}_t$ is nef of degree
$p+2=3$. Let $H^{\mathrm{et}}\subset H^{\mathrm{st}}$ be the open subset over which
the chosen component $\widetilde D$ of the ordered-pair locus is finite
\'etale. Set $T^\circ:=\beta^{-1}(H^{\mathrm{et}})$ as in the proof of Lemma \ref{lem:three-sections}.
For every $t\in T^\circ$, the map $\mu_t$ is standard and
$\mathbf a(t),\mathbf b(t)$ are distinct points of $\Sigma_t$ with
the same image in $X$.

\begin{lemma}\label{lem:positive-subbundle}
\leavevmode
\begin{enumerate}
\item The dual evaluation map
$\mathcal{E}\to\varrho^*(\varrho_*\mathcal{E}^\vee)^\vee$ is surjective.
Its kernel $\mathcal{F}$ is a rank-two subbundle of $\mathcal{E}$
with $\deg\mathcal{F}_t=3$ for every $t\in T$. The homomorphism
$d\mu_\Sigma\colon T_{\Sigma/T}\to\mathcal{E}$ factors through
$\mathcal{F}$. For $t\in T^\circ$, the bundle $\mathcal{F}_t$ is the
$\mathcal{O}(2)\oplus\mathcal{O}(1)$ summand in \eqref{eq:standard}.

\item The subbundles $\mathbf{a}^*\mathcal{F}$ and
$\mathbf{b}^*\mathcal{F}$ of $\varepsilon_T^*T_X$ coincide. Denote by $\mathcal{P}:=\mathbf{a}^*\mathcal{F}=\mathbf{b}^*\mathcal{F}\subset\varepsilon_T^*T_X$. For every $t\in T^\circ$, $\mathcal{P}_t$ is spanned by the two
lines $d\mu_t(T_{\mathbf{a}(t)}\Sigma_t)$ and
$d\mu_t(T_{\mathbf{b}(t)}\Sigma_t)$.
\end{enumerate}
\end{lemma}

\begin{proof}
(i) The sheaf $\mathcal{E}^\vee$ is locally free on $\Sigma$ and
$\varrho$ is flat, so $\mathcal{E}^\vee$ is flat over $T$. Hence
$\varrho_*\mathcal{E}^\vee$ is torsion-free on the smooth curve $T$, which must be locally free. Fix $t\in T$ and apply $\varrho_*$ to the
restriction sequence
\[
 0\longrightarrow\mathcal{E}^\vee(-\Sigma_t)
 \longrightarrow\mathcal{E}^\vee
 \longrightarrow\mathcal{E}_t^\vee\longrightarrow0 .
\]
Since $\Sigma_t=\varrho^*t$ as divisors, the projection formula gives
$\varrho_*(\mathcal{E}^\vee(-\Sigma_t))=(\varrho_*\mathcal{E}^\vee)(-t)$.
Then the restriction map
$(\varrho_*\mathcal{E}^\vee)|_t\lhook\joinrel\longrightarrow
 H^0(\Sigma_t,\mathcal{E}_t^\vee)$
is injective. For $t\in T^\circ$ the curve $\mu_t$ is standard, so
$h^0(\Sigma_t,\mathcal{E}_t^\vee)=n-2$.  It follows that $\varrho_*\mathcal{E}^\vee$
has rank $n-2$ and the restriction map above is an
isomorphism  for $t\in T^\circ$.

As $\mathcal{E}_t$ is nef for all $t$,  any nonzero section of
$\mathcal{E}_t^\vee$ vanishes nowhere by
\cite[Proposition~1.16]{DPS1994}. Thus for every $u\in\Sigma_t$,
evaluation at $u$ is injective on $H^0(\Sigma_t,\mathcal{E}_t^\vee)$.
Since the restriction map is injective, we know that
$\varrho^*(\varrho_*\mathcal{E}^\vee)\to\mathcal{E}^\vee$ is injective on
the fiber at every point of $\Sigma$. It is a subbundle
inclusion, and there is an exact sequence
\[
 0\longrightarrow\mathcal{F}\longrightarrow\mathcal{E}
 \longrightarrow\varrho^*(\varrho_*\mathcal{E}^\vee)^\vee
 \longrightarrow0 .
\]
The quotient is trivial on every $\Sigma_t$, so
$\deg\mathcal{F}_t=\deg\mathcal{E}_t=3$. On each $\Sigma_t$, the
composite of $d\mu_\Sigma|_{T_{\Sigma/T}}$ with the quotient map is a
homomorphism $\mathcal{O}(2)\to\mathcal{O}^{\oplus(n-2)}$, which must be  zero. Hence $d\mu_\Sigma|_{T_{\Sigma/T}}$
factors through $\mathcal{F}$.

Now let $t\in T^\circ$. The global sections of $\mathcal{E}_t^\vee$
generate its trivial summand, and the restriction map is an isomorphism
at $t$. 
Hence the kernel $\mathcal{F}_t$ of the dual evaluation is the
$\mathcal{O}(2)\oplus\mathcal{O}(1)$ summand of $\mathcal{E}_t$.

(ii)  Let $t\in T^\circ$ and $y:=\varepsilon_T(t)$. The quotient
$N_{\mu_t}^+:=\mathcal{F}_t/d\mu_t(T_{\Sigma_t})$ is the unique line
subbundle of degree one of the normal bundle $N_{\mu_t}$. Since $g_D$ and
$\varepsilon$ are \'etale, we have an isomorphism
\[
 e_t=d\varepsilon_{\delta_T(t)}\circ
 (\chi_{\beta(t)}\circ dg_D)^{-1}\colon
 H^0(\Sigma_t,N_{\mu_t})\xrightarrow{\ \sim\ }T_yX .
\]
For $u\in\{\mathbf{a}(t),\mathbf{b}(t)\}$,  we have
$\operatorname{pr}_u\circ e_t(s)=s(u)$ for every
$s\in H^0(\Sigma_t,N_{\mu_t})$ by \eqref{eq:standard-normal-evaluation}. As
$\operatorname{pr}_u^{-1}\bigl((N_{\mu_t}^+)_u\bigr)=\mathcal{F}|_u$, a
dimension count gives
\[
 e_t\bigl(H^0(\Sigma_t,N_{\mu_t}^+)\bigr)=\mathcal{F}|_u,
 \qquad
 e_t\bigl(H^0(\Sigma_t,N_{\mu_t}^+(-u))\bigr)=d\mu_t(T_u\Sigma_t).
\]
By the first equality, $\mathcal{F}|_{\mathbf{a}(t)}$ and
$\mathcal{F}|_{\mathbf{b}(t)}$ are both equal to
$e_t\bigl(H^0(\Sigma_t,N_{\mu_t}^+)\bigr)$, so they coincide. Now
$N_{\mu_t}^+\simeq\mathcal{O}(1)$, so the kernels of evaluation at the two
distinct points $\mathbf{a}(t)$ and $\mathbf{b}(t)$ are distinct lines in
the two-dimensional space $H^0(\Sigma_t,N_{\mu_t}^+)$. By the second
equality, the lines $d\mu_t(T_{\mathbf{a}(t)}\Sigma_t)$ and
$d\mu_t(T_{\mathbf{b}(t)}\Sigma_t)$ are distinct and they span the common
plane.
This shows that $\mathbf{a}^*\mathcal{F}$ and
$\mathbf{b}^*\mathcal{F}$ agree
over $T^\circ$. They are two sections of the Grassmann bundle of
two-dimensional subspaces of $\varepsilon_T^*T_X$, so the two
sections agree on all of $T$.
\end{proof}

For a section $\mathbf s\colon T\to\Sigma$, let
$N_{\mathbf s/\Sigma}:=\mathbf s^*T_{\Sigma/T}$ be its normal bundle. We also use $\mathbf s$ to
denote the curve $\mathbf s(T)\subset\Sigma$ when computing intersection numbers. For two distinct sections
$\mathbf a,\mathbf b$, let
$  \Delta_{\mathbf a\mathbf b}
  :=\mathbf a^*\bigl(\mathbf b(T)\bigr)
  =\mathbf b^*\bigl(\mathbf a(T)\bigr)
$
be the effective divisor on $T$ supported on
$\{t\in T\mid \mathbf a(t)=\mathbf b(t)\}$, with multiplicities given by
the local intersection numbers of $\mathbf a$ and $\mathbf b$. In
particular, $\deg\Delta_{\mathbf a\mathbf b}=\mathbf a\cdot\mathbf b$.

\begin{lemma}\label{lem:wedge-vanishing}
The differential of $\mu_\Sigma$ induces an injective homomorphism of
sheaves
\[
 \bigl(N_{\mathbf a/\Sigma}\oplus N_{\mathbf b/\Sigma}\bigr)
 (\Delta_{\mathbf a\mathbf b})
 \lhook\joinrel\longrightarrow\mathcal P.
\]
\end{lemma}

\begin{proof}
By Lemma~\ref{lem:positive-subbundle}, the relative differential of
$\mu_\Sigma$ restricts to homomorphisms
$N_{\mathbf a/\Sigma}\to\mathcal P$ and $N_{\mathbf b/\Sigma}\to\mathcal P$.
We first show that both factor through
$\mathcal P(-\Delta_{\mathbf a\mathbf b})$. This is a local statement on
$T$ and it is vacuous away from the support of
$\Delta_{\mathbf a\mathbf b}$. So let $t_0\in T$ satisfy
$\mathbf a(t_0)=\mathbf b(t_0)$. Near $t_0$, choose a fiber coordinate $z$
on $\Sigma$ with $\mathbf a=\{z=0\}$ and $\mathbf b=\{z=\zeta(t)\}$. Then
$\partial_z$ generates $N_{\mathbf a/\Sigma}$ along $\mathbf a$ and
$N_{\mathbf b/\Sigma}$ along $\mathbf b$. The divisor $\Delta_{\mathbf a\mathbf b}$
is defined by $\zeta=0$ near $t_0$. As $\mathbf a\neq\mathbf b$, the
function $\zeta$ is not  a zero-divisor.

As $\mu_\Sigma(t,0)=\varepsilon_T(t)$, we
can write $\mu_\Sigma(t,z)-\varepsilon_T(t)=z\,q(t,z)$ with $q$
holomorphic. We also have $\mu_\Sigma(t,\zeta(t))=\varepsilon_T(t)$, implying that $\zeta(t)\,q(t,\zeta(t))=0$. Hence $q(t,\zeta(t))=0$, and $q(t, z)$ is
divisible by $z-\zeta(t)$. It follows that
\[
 \mu_\Sigma(t,z)-\varepsilon_T(t)=z\bigl(z-\zeta(t)\bigr)g(t,z)
\]
for some holomorphic vector-valued function $g$. Then we have
\[
 \partial_z\mu_\Sigma(t,0)=-\zeta(t)\,g(t,0),
 \qquad
 \partial_z\mu_\Sigma(t,\zeta(t))=\zeta(t)\,g(t,\zeta(t)).
\]
So the images of $\partial_z$ along $\mathbf a$ and $\mathbf b$ are
sections of $\mathcal P$ that are divisible by $\zeta$ in
$\varepsilon_T^*T_X$. They are also divisible by $\zeta$ in $\mathcal P$.
To see this, suppose $s=\zeta w$ with $s\in\mathcal P$ and
$w\in\varepsilon_T^*T_X$. 
Let $\bar w$ be the class of $w$ in $\varepsilon_T^*T_X/\mathcal P$.
Then $\zeta\bar w=0$ because $\zeta w=s\in\mathcal P$.
Since $\mathcal P$ is a subbundle, $\varepsilon_T^*T_X/\mathcal{P}$ is locally free. Then $\zeta\bar w=0$  implies that $\bar w=0$ and $w\in\mathcal P$.
Both homomorphisms $N_{\mathbf a/\Sigma}\rightarrow\mathcal P$ and $N_{\mathbf b/\Sigma}\rightarrow\mathcal P$ take values in
$\mathcal P(-\Delta_{\mathbf a\mathbf b})$. Then we obtain  a homomorphism
\[
 \varphi\colon
 \bigl(N_{\mathbf a/\Sigma}\oplus N_{\mathbf b/\Sigma}\bigr)
 (\Delta_{\mathbf a\mathbf b})\longrightarrow\mathcal P.
\]

It remains to show that $\varphi$ is injective. Over the open set
$T^\circ\subset T$ where $\mathbf a\neq\mathbf b$, the map $\varphi$ is
the sum of the two differentials, whose images are the tangent lines of
Lemma~\ref{lem:positive-subbundle}\textup{(ii)}. 
These lines are linearly
independent, so $\varphi$ is injective at the general point of $T$. The
sheaf $\ker\varphi$ is a subsheaf of the locally free sheaf
$\bigl(N_{\mathbf a/\Sigma}\oplus N_{\mathbf b/\Sigma}\bigr)
(\Delta_{\mathbf a\mathbf b})$ on the integral curve $T$, and it vanishes
generically, so it is zero.
\end{proof}

\begin{proof}[Proof of Theorem~\ref{thm:smoothness}]
The case $p\geq2$ has already been treated, so we assume that $p=1$ and
that the general member of $H$ is singular to derive a
contradiction. Let $F_\Sigma$ be a fiber of $\varrho$ and let  $A_\Sigma:=\mu_\Sigma^*A_X$, where $A_X$ is an ample
divisor on $X$. We use
$\equiv$ to denote numerical equivalence on $\Sigma$.

We begin with the numerical classes of the sections. Since
$\Sigma\to T$ is a $\PP^1$-bundle, the numerical classes of $\mathbf s_x$
and $F_\Sigma$ form a basis, and we may write
$\mathbf a\equiv\mathbf s_x+cF_\Sigma$ and
$\mathbf b\equiv\mathbf s_x+c'F_\Sigma$ with $c,c'\in\mathbb Z$. As
$\mu_\Sigma\circ\mathbf a=\mu_\Sigma\circ\mathbf b$, we have
$A_\Sigma\cdot\mathbf a=A_\Sigma\cdot\mathbf b$. As the section $\mathbf s_x$ is
contracted to the point $x$,
$A_\Sigma\cdot\mathbf s_x=0$, thus
$c\,(A_\Sigma\cdot F_\Sigma)=c'\,(A_\Sigma\cdot F_\Sigma)$. As
$A_\Sigma\cdot F_\Sigma>0$, we get $c=c'$ and 
$\mathbf a\equiv\mathbf b$. Therefore
 $\mathbf a^2=\mathbf b^2=\mathbf a\cdot\mathbf b.$

Next we determine the sign of $c$. 
Since $\mu_\Sigma(\Sigma)$ is a surface and $\mu_\Sigma$ contracts
$\mathbf s_x$, the Hodge index theorem gives $\mathbf s_x^2<0$.
Intersecting
$\mathbf a-\mathbf s_x\equiv cF_\Sigma$ with $\mathbf s_x$ gives
$c=\mathbf a\cdot\mathbf s_x-\mathbf s_x^2$.
As $\mathbf a$ and $\mathbf s_x$ are distinct sections, we obtain
$c >0$.
%From $A_\Sigma\cdot\mathbf s_x=0$ we find
%\[
 %A_\Sigma\equiv(A_\Sigma\cdot F_\Sigma)\bigl(\mathbf s_x-\mathbf s_x^2F_\Sigma\bigr),
 %\qquad\text{hence}\qquad
 %A_\Sigma^2=-(A_\Sigma\cdot F_\Sigma)^2\,\mathbf s_x^2 .
%\]
%Since $\mu_\Sigma(\Sigma)$ is a surface, $A_\Sigma$ is nef and big, so
%$A_\Sigma^2>0$ and therefore $\mathbf s_x^2<0$. 
 Intersecting instead
with $\mathbf a$  gives
$c=\mathbf a^2-\mathbf a\cdot\mathbf s_x=\mathbf a\cdot\mathbf b-\mathbf a\cdot\mathbf s_x$.
In particular 
$ \mathbf a\cdot\mathbf b=\mathbf a\cdot\mathbf s_x+c>0.$

We now bound $\deg\det\mathcal P$ from above. Since
$\mathcal P=\mathbf a^*\mathcal F$, we have
\[
 \deg\det\mathcal P
 =\det\mathcal F\cdot\mathbf a
 =\det\mathcal F\cdot\mathbf s_x+c\,\bigl(\det\mathcal F\cdot F_\Sigma\bigr)
 =\deg\bigl(\mathbf s_x^*\det\mathcal F\bigr)+3c,
\]
where the last step uses $\deg\mathcal F_t=3$ for the restriction of
$\mathcal F$ to a fiber. The composite $\mu_\Sigma\circ\mathbf s_x$ is
constant with value $x$, so $\mathbf s_x^*\mu_\Sigma^*T_X=T_xX\otimes\OO_T$
is trivial and $\mathbf s_x^*\mathcal F\subset T_xX\otimes\OO_T$ is a
rank-two subbundle. Taking determinants, the line bundle
$\mathbf s_x^*\det\mathcal F$ embeds in the trivial bundle
$\bigwedge^2T_xX\otimes\OO_T$, so its degree is at most zero. Since $c=\mathbf a\cdot\mathbf b-\mathbf a\cdot\mathbf s_x\leq
\mathbf a\cdot\mathbf b$, we obtain
\begin{equation}\label{eq:upper}
 \deg\det\mathcal P\leq3c\leq3\,\mathbf a\cdot\mathbf b .
\end{equation}

On the other hand, by taking the determinants of the injection in  Lemma~\ref{lem:wedge-vanishing}, we obtain an injection 
\[
 N_{\mathbf a/\Sigma}\otimes N_{\mathbf b/\Sigma}(2\Delta_{\mathbf a\mathbf b})
 \hookrightarrow\det\mathcal P.
\]
Recall that for a section $\mathbf s$ we have $\deg N_{\mathbf s/\Sigma}=\mathbf s^2$
and $\deg\Delta_{\mathbf a\mathbf b}=\mathbf a\cdot\mathbf b$.  Thus we obtain
\[
 4\,\mathbf a\cdot\mathbf b
 =\mathbf a^2+\mathbf b^2+2\deg\Delta_{\mathbf a\mathbf b}
 \leq\deg\det\mathcal P .
\]
Combined with \eqref{eq:upper}, this gives
$4\,\mathbf a\cdot\mathbf b\leq3\,\mathbf a\cdot\mathbf b$, which
contradicts $\mathbf a\cdot\mathbf b >0$. 
\end{proof}

For $p=0$, the general member of a minimal rational component can be singular as shown by the following example
(see for example \cite[Proposition~2.5]{Testa2009}). 

\begin{example}\label{ex:delpezzo-zero}
Let $X$ be a smooth del Pezzo surface of degree two.
The linear system $|-K_X|$ induces a map
$\pi\colon X\to\PP^2$, which is  a double cover branched along a
smooth quartic $\Gamma_4$. Let $L$ be a general tangent line to
$\Gamma_4$, so that $L\cdot\Gamma_4=2o+o_1+o_2$ with $o,o_1,o_2$
distinct. Then  $C:=\pi^{-1}(L)\in|-K_X|$ is irreducible with
a single ordinary node over $o$. For its normalization
$f\colon\PP^1\to X$, the composite $\pi\circ f$ is the double cover of $L$ branched at $o_1,o_2$.
The map $f$ is an immersion with $\deg N_f=-K_X\cdot C-2=0$. Hence
$N_f\simeq\OO_{\PP^1}$, $f^*T_X\simeq\OO(2)\oplus\OO$ and $f$ is free.
By \cite[II.1.7 and II.2.15]{KollarRC}, the space of rational curves is
smooth of dimension $-K_X\cdot C+2-3=1$ at $[C]$. 
The tangent lines of
$\Gamma_4$ form an irreducible one-parameter family, so the curves
$\pi^{-1}(L)$ are dense in an irreducible component $\mathcal K$. Through
a general point of $\PP^2$ there pass exactly twelve tangent lines to
$\Gamma_4$, the degree of the dual curve. It follows that $\mathcal K$
covers $X$ and that finitely many members pass through a general point.
So $\mathcal K$ is a minimal rational component with $p=0$ whose general
member is singular.
\end{example}

\section{Jets and differential equations}\label{sec:finite}

In this section we recall the notions of jets, prolongations and
involutivity that are needed for Proposition~\ref{prop:transport}. That
proposition produces a local biholomorphism $g$ with $g^*\sigma'=\sigma$
from a holomorphic section of a finite prolongation.

\subsection{Jet equations, prolongation, and involutivity}\label{subsec:source}
Let $Y,Z$ be complex manifolds of dimension $d\geq1$. Two germs
$g_1,g_2\colon(Y,y)\to(Z,z)$ have the same $k$-jet if their coordinate
expressions agree modulo $\mm_y^{k+1}$ and we denote their class by
$\jet_y^k g_i$. For $k\geq1$ let $J_k^*(Y,Z)$ be
the space of $k$-jets with invertible first derivative, and denote by
$J_0^*(Y,Z)\coloneqq Y\times Z$. Define 
\begin{eqnarray*}
&& \mathsf{s}:  J_k^*(Y, Z)\rightarrow Y,\quad \mathsf{s}(\jet_y^k g)=y, \\
&& \mathsf{t}: J_k^*(Y, Z)\rightarrow Z, \quad \mathsf{t}(\jet_y^k g)=g(y).
\end{eqnarray*}
and call them the \emph{source map} and the \emph{target map}, respectively. 
For $k\geq 1$ the fiber of $J_k^*(Y, Z)\rightarrow Y\times Z$ over $(y,z)$ is
$\operatorname{Isom}\bigl((y/Y)_k,(z/Z)_k\bigr)$. The composition and the inversion make $J_k^*(Y,Y)$ a groupoid over $Y$, with identity section
$y\mapsto\jet_y^k\id_Y$. For $k \geq \ell$, we write $\pi_{k,\ell}\colon J_k^*(Y,Z)\to J_\ell^*(Y,Z)$ for the truncation map. For jet bundles and total derivatives we refer to
\cite[Sections~4.1, 4.3 and~6.2]{Saunders1989}, and for analytic equations
and their defining ideals to \cite[Chapter~II, Section~1]{Malgrange2005}.

\begin{definition}
An \emph{equation of order $\ell\geq1$} is a closed analytic subspace
$\mathscr E\subset J_\ell^*(Y,Z)$, possibly nonreduced. A local
biholomorphism $g\colon O\to Z$, with $O\subset Y$ open, is a
\emph{solution} of $\mathscr E$ if $\jet^\ell g\colon O\to J_\ell^*(Y,Z)$
factors through $\mathscr E$. A holomorphic section
$f\colon O\to J_\ell^*(Y,Z)$ of $\mathsf s$ is \emph{holonomic} if
$f=\jet^\ell(\mathsf t\circ f)$.
\end{definition}

Choose coordinates $y^1,\dots,y^d$ on $Y$ and $z^1,\dots,z^d$ on $Z$.
The jet $\jet_y^kg$ has coordinate $(y^i, (z^j_\alpha)_{0\leq|\alpha|\leq k})$, where $z^j_\alpha\coloneqq\partial^\alpha g^j(y)$.
The coefficients of order zero $z^j_0$ are the coordinates of $g(y)$.
Here $\alpha\in\mathbb Z_{\geq0}^d$ and $\boldsymbol e_i$ is the $i$-th unit multi-index $(\alpha_1,\ldots,\alpha_d)$ with $\alpha_j=\delta_{ij}$. A section $f$ of $\mathsf{s}: J_k^*(Y, Z)\rightarrow Y$ with coefficients
$f^j_\alpha$, namely $f(y)=(y, f^j_\alpha(y))$, is holonomic if and only if $\partial_{y^i}f^j_\alpha=f^j_{\alpha+\boldsymbol e_i}$ for $1\leq i,j\leq d$ and $|\alpha|<k$.
In fact, for $\alpha=0$ this says that $f^j_{\boldsymbol e_i}=\partial_{y^i}(z^j\circ\mathsf t\circ f)$,
and the general case follows by induction on $|\alpha|$. In particular, a
holonomic section of $\mathsf s\colon\mathscr E\to Y$ yields a solution
$\mathsf t\circ f$ of the equation $\mathscr E$.

It will be convenient to work over nonreduced base spaces. For a morphism
$a\colon T\to Y$ of complex spaces, with $T$ possibly nonreduced, let
$\Gamma_a\subset T\times Y$ be its graph. 
The \emph{$m$-th thickening} of
$\Gamma_a$ is $\Gamma_a^{(m)}
 \coloneqq (\Gamma_a,\OO_{T\times Y}/\mathcal I_{\Gamma_a}^{m+1})$;
locally its ideal is the $(m+1)$-st power of the ideal generated by
$y^i-y^i\circ a$ for $1\leq i\leq d$. If $a$ is constant with value $y$, then
$\Gamma_a^{(m)}=T\times(y/Y)_m$. A morphism $v\colon T\to J_k^*(Y,Z)$ is
the same thing as an isomorphism over $T$ from
$\Gamma_{\mathsf s\circ v}^{(k)}$ to $\Gamma_{\mathsf t\circ v}^{(k)}$ that carries
one graph onto the other.

For a local holomorphic function $P$ on $J_k^*(Y,Z)$ we define the total
derivative $\mathcal D_iP$ on $J_{k+1}^*(Y,Z)$ by
\begin{eqnarray*}
 \mathcal D_iP
 \coloneqq \frac{\partial P}{\partial y^i}
  +\sum_{j=1}^d\sum_{|\alpha|\leq k}
       z^j_{\alpha+\boldsymbol e_i}
       \frac{\partial P}{\partial z^j_\alpha}.
\end{eqnarray*}
By the chain rule,
$\partial_{y^i}\bigl(P(\jet^kg)\bigr)=(\mathcal D_iP)(\jet^{k+1}g)$.

\begin{definition}
Let $\mathscr{E}\subset J_\ell^*(Y,Z)$ be an equation. The \emph{$m$-th prolongation}
$\pr^m\mathscr{E}\subset J_{\ell+m}^*(Y,Z)$ is defined as follows. Take a coordinate chart $W$ of $J_\ell^*(Y,Z)$, and suppose the ideal of $\mathscr{E}\cap W$ is defined by the functions $P_\nu$. Then $\pr^m\mathscr{E}\cap\pi_{\ell+m, \ell}^{-1}(W)$ is the closed subspace defined
by the functions $\mathcal D^\alpha P_\nu$ with $|\alpha|\leq m$, where
$\mathcal D^\alpha\coloneqq \mathcal D_1^{\alpha_1}\cdots\mathcal D_d^{\alpha_d}$. 
\end{definition}

Note that
$\mathcal D^\alpha P_\nu(\jet^{\ell+m}_yg)=\partial^\alpha(P_\nu\circ\jet^\ell g)(y)$, hence $\jet_y^{\ell+m}g\in\pr^m\mathscr E$ if and only if
$\jet^\ell g|_{(y/Y)_m}$ factors through $\mathscr E$. 
Moreover, the definition of $m$-th prolongation $\pr^m\mathscr E\subset J_{\ell+m}^*(Y,Z)$ depends only on $\mathscr{E}$, and it is independent of the choice of local generators $P_\nu$.

Now let $\sigma\coloneqq (D_1,D_2)$ and $\sigma'\coloneqq (D'_1,D'_2)$ be ordered pairs of
tangent subbundles on $Y$ and $Z$ with $\rk D_i=\rk D'_i$, $i=1, 2$. There is a canonical isomorphism
$\mathsf d\colon\mathsf s^*T_Y\xrightarrow{\sim}\mathsf t^*T_Z$ on $J_1^*(Y,Z)$, and at
$\jet_y^1g$ it is exact $dg_y$. 
We define $R_1(\sigma,\sigma')\subset J_1^*(Y, Z)$ by the vanishing
of the compositions
\[
 \mathsf s^*D_i\longrightarrow\mathsf s^*T_Y
 \xrightarrow{\ \mathsf d\ }\mathsf t^*T_Z
 \longrightarrow\mathsf t^*(T_Z/D'_i),\qquad i=1,2,
\]
and define $R_k(\sigma,\sigma')\coloneqq\pr^{k-1}R_1(\sigma,\sigma')$. The
vanishing is equivalent to $\mathsf d(\mathsf s^*D_i)=\mathsf t^*D'_i$.
In particular, for a local biholomorphism $g$,
\begin{equation}\label{eq:preservation-defect}
 \jet_y^kg\in R_k(\sigma,\sigma')
 \quad\Longleftrightarrow\quad
 (g^*\sigma')|_{(y/Y)_{k-1}}=\sigma|_{(y/Y)_{k-1}},
\end{equation}
where $g^*D'_i\coloneqq (dg)^{-1}(D'_i)$. The right-hand side depends only on the
$k$-jet of $g$.

The equivalence \eqref{eq:preservation-defect} also holds for every
$v\colon T\to J_k^*(Y,Z)$, even when $T$ is nonreduced. Let
$ F\colon \Gamma_{\mathsf s\circ v}^{(k)}
 \xrightarrow{\ \sim\ }
 \Gamma_{\mathsf t\circ v}^{(k)}$
be the corresponding isomorphism over $T$. The relative
Jacobian $d_{/T}F=(\partial F^b/\partial y^e)_{b,e}$ is well defined on
the $(k-1)$-st source thickening. 
Since $R_k(\sigma,\sigma')$ is defined by $\mathcal D^\alpha P=0$
for $|\alpha|<k$, where $P$ ranges over the local matrix entries of
the maps $\mathsf s^*D_i\to\mathsf t^*(T_Z/D'_i)$ induced by the
universal derivative $\mathsf d$ for $i=1,2$, we obtain
\[
 v \text{ factors through } R_k(\sigma,\sigma')
 \quad\Longleftrightarrow\quad
 d_{/T}F(D_i)=F^*D'_i
 \quad\text{on }\Gamma_{\mathsf s\circ v}^{(k-1)},\quad i=1,2.
\]
The chain rule shows that this condition is preserved under composition
and inversion.

\begin{definition}
An equation $\mathscr E\subset J_\ell^*(Y,Y)$ is a \emph{strict
subgroupoid} if it contains the identity section and if composition and
inversion restrict to morphisms
\[
 \mathscr E\times_{\mathsf s,Y,\mathsf t}\mathscr E
 \longrightarrow\mathscr E,\quad(v_2,v_1)\longmapsto v_2\circ v_1,
 \qquad
 \mathscr E\longrightarrow\mathscr E,\quad v\longmapsto v^{-1}.
\]
\end{definition}

Equivalently, $\mathscr E(T)$ is a subgroupoid of $J_\ell^*(Y,Y)(T)$ over
$Y(T)$ for every test space $T$ \cite[Section~1.1]{Malgrange2017}. By the
preceding discussion, $\revnotation{R_k(\sigma,\sigma)}$ is a strict subgroupoid.

%Finally we record an estimate. 
Let $0\leq r\leq k$ and let
$v\colon T\to J_k^*(Y,Z)$ be a morphism. It defines a morphism
$\mathsf{ev}_r\colon\Gamma_{\revnotation{\mathsf s\circ v}}^{(r)}\to Z$, namely the
restriction to $\Gamma_{\revnotation{\mathsf s\circ v}}^{(r)}$ of the isomorphism of $k$-th
thickenings $\Gamma_{\revnotation{\mathsf s\circ v}}^{(k)}\cong \Gamma_{\revnotation{\mathsf t\circ v}}^{(k)}$, followed by the projection to $Z$. Let $\mathcal J$ be the
ideal of the graph section in $\OO_{\Gamma_{\revnotation{\mathsf s\circ v}}^{(r)}}$, so that
$\mathcal J^{r+1}=0$. For $z\in Z$ let $\mathcal I_z\subset\OO_T$ be the
ideal of the scheme-theoretic fiber $\revnotation{(\mathsf t\circ v)^{-1}}(z)$, and denote its
extension to $\Gamma_{\revnotation{\mathsf s\circ v}}^{(r)}$ by the same symbol. 

Take $f\in\mathfrak m_z$, then $\mathsf{ev}_r^*f-(\mathsf t\circ v)^*f$ vanishes on the graph $\Gamma_{\mathsf s\circ v}$, i.e., $\mathsf{ev}_r^*f-(\mathsf t\circ v)^*f\in \mathcal J$.
Since $(\mathsf t\circ v)^*f\in \mathcal I_z$, we can conclude that $\mathsf{ev}_r^*\mathfrak{m}_z\subset \mathcal{I}_z+\mathcal{J}$.
Since
$\mathcal J^{r+1}=0$,  we have
\begin{equation}\label{eq:jet-evaluation-order}
 \mm_z^{r+m}\OO_{\Gamma_{\revnotation{\mathsf s\circ v}}^{(r)}}
 \subset(\mathcal I_z+\mathcal J)^{r+m}\subset\mathcal I_z^m
 \qquad(m\geq1).
\end{equation}

Let $\mathscr E\subset J_\ell^*(Y,Z)$ be an equation and take $v\in\mathscr E$. The relative tangent space
of $\pi_{\ell,\ell-1}$ at $v$ is
\[
 V_\ell(v)\simeq\operatorname{Sym}^\ell T_{\revnotation{\mathsf s(v)}}^*Y\otimes T_{\revnotation{\mathsf t(v)}}Z.
\]
It is the set of variations of the highest-order coefficients with the lower-order ones fixed.

\begin{definition}
We call $T_v\mathscr E\cap V_\ell(v)$ the \emph{symbol space} of $\mathscr E$ at $v$.
Let $\mathcal N_{\mathscr E,\ell}$ be the image of the relative conormal
map
\[
 \mathcal I_{\mathscr E}/\mathcal I_{\mathscr E}^2
 \longrightarrow
 \Omega^1_{J_\ell^*(Y,Z)/J_{\ell-1}^*(Y,Z)}\big|_{\mathscr E}
 \simeq(\mathcal S_{\mathscr E})_\ell\otimes\mathsf t^*\Omega_Z^1,
\]
where $\mathcal S_{\mathscr E}\coloneqq \operatorname{Sym}_{\OO_{\mathscr E}}(\mathsf s^*T_Y)$. Here the homogeneous component $ (\mathcal S_{\mathscr E}\,\mathcal N_{\mathscr E,\ell})_e$ is $ (\mathcal S_{\mathscr E})_{e-\ell}\,\mathcal N_{\mathscr E,\ell}$ if $e\geq \ell$ and zero otherwise.
The \emph{characteristic module} of $\mathscr E$ is the graded
$\mathcal S_{\mathscr E}$-module
\begin{eqnarray*}
\mathcal M_{\mathscr E}
 \coloneqq \frac{\mathcal S_{\mathscr E}\otimes\mathsf t^*\Omega_Z^1}
        {\mathcal S_{\mathscr E}\,\mathcal N_{\mathscr E,\ell}}. 
\end{eqnarray*}
Let $\mathcal M_{\mathscr E}(v)$ be the fiber of $\mathcal{M}_{\mathscr{E}}$ at $v$. It is a graded
module over $\operatorname{Sym}T_{\revnotation{\mathsf s(v)}}Y$.
\end{definition}

If $\mathscr{E}$ is smooth, then $\mathcal M_{\mathscr E}(v)_\ell$
is the dual of the symbol space. Using the local coordinates, the relative differential of a local function $P$ on
$J_\ell^*(Y,Z)$ is written as
\[
 \revnotation{\delta P
 \coloneqq \sum_{j=1}^d\sum_{|\alpha|=\ell}
      \frac{\partial P}{\partial z^j_\alpha}\,
      \xi^\alpha\,\delta z^j} ,
\]
where $\xi_i$ stands for $\partial/\partial y^i$ in degree one and
$\delta z^j$ for $dz^j$ in degree zero. A direct calculation shows that $\delta(\mathcal D_iP)=\xi_i\,\delta P$.
We refer to \cite[Definition~1.2]{Malgrange2017} for the symbol and the characteristic module.

\begin{definition}
The equation $\mathscr E\subset J_\ell^*(Y, Z)$ is said to be \emph{involutive} if the following hold:
\begin{enumerate}
\item $\mathscr E$ is smooth;
\item $\pr^1\mathscr E\to\mathscr E$ is smooth and surjective;
\item every homogeneous part of $\mathcal M_{\mathscr E}$ is locally free
over $\OO_{\mathscr E}$, and for every $v\in\mathscr E$ the graded fiber
$\mathcal M_{\mathscr E}(v)$ is $\ell$-acyclic.
\end{enumerate}
\end{definition}

Here \emph{$\ell$-acyclic} in the definition above means that
\[
 \bigwedge^{i+1}T_{\revnotation{\mathsf s(v)}}Y\otimes\mathcal M_{\mathscr E}(v)_{j-1}
 \longrightarrow
 \bigwedge^iT_{\revnotation{\mathsf s(v)}}Y\otimes\mathcal M_{\mathscr E}(v)_j
 \longrightarrow
 \bigwedge^{i-1}T_{\revnotation{\mathsf s(v)}}Y\otimes\mathcal M_{\mathscr E}(v)_{j+1}
\]
is exact in the middle for $1\leq i\leq d$ and $j\geq\ell$, where the maps
are the Koszul differentials induced by multiplication in
$\operatorname{Sym}T_{\revnotation{\mathsf s(v)}}Y$. More precisely, for each $i$ and $j$ the linear map $\wedge^i T_{\mathsf s(v)}Y\otimes \mathcal M_{\mathscr E}(v)_j\rightarrow\wedge^{i-1}T_{\mathsf s(v)}Y\otimes \mathcal M_{\mathscr E}(v)_{j+1}$ is defined as $((x_1\wedge\cdots\wedge x_i)\otimes m)\mapsto \sum_{r=1}^i (-1)^{r-1}(x_1\wedge\cdots\wedge\hat{x_r}\wedge\cdots\wedge x_i)\otimes (x_r m)$.

This agrees with \cite[Definition~1.3]{Malgrange2017}. The remaining
exactness, namely at $i=0$, is automatic. It says that
$T_{\revnotation{\mathsf s(v)}}Y\otimes\mathcal M_{\mathscr E}(v)_{j-1}\to\mathcal M_{\mathscr E}(v)_j$
is surjective for $j\geq\ell\geq1$, which holds because
$\mathcal M_{\mathscr E}(v)$ is generated in degree zero.

If $\mathscr E$ is smooth, its first prolongation can be described as
follows  (see \cite[Lemma~II.4.5 and Section~II.4.6]{Malgrange2005}). An
$(\ell+1)$-jet $\revnotation{w\coloneqq \jet_y^{\ell+1}g}$ over $\revnotation{v\coloneqq \jet_y^\ell g}\in\mathscr E$
determines a linear map
\[
 T_yY\xrightarrow{\ d(\jet^\ell g)_y\ }T_vJ_\ell^*(Y,Z)
 \longrightarrow T_vJ_\ell^*(Y,Z)/T_v\mathscr E .
\]
As $w$ varies, these maps form a holomorphic bundle homomorphism on
$\pi_{\ell+1,\ell}^{-1}(\mathscr E)$. In a conormal frame $dP_\nu$ its
entries are $\mathcal D_iP_\nu$, so its zero scheme is $\pr^1\mathscr E$.
In particular, $w\in\pr^1\mathscr E$ if and only if
$d(\jet^\ell g)_y(T_yY)\subset T_v\mathscr E$. Now suppose that
conditions \textup{(i)} and \textup{(ii)} hold. Then for every
$v\in\mathscr E$ there is a $w\in\pr^1\mathscr E$ over $v$. Take a local biholomorphic map $g$ such that $w=\jet_y^{\ell+1}g$ and thus $v=\jet_y^\ell g$. Since
$d\mathsf s_v\circ d(\jet^\ell g)_y=\id_{T_yY}$, the differential
$d\mathsf s_v\colon T_v\mathscr E\to T_yY$ is surjective. Thus
$\mathsf s|_{\mathscr E}$ is a submersion.

We will use the following form of the Cartan--K\"ahler existence  theorem
(\cite[Theorem~1.9]{Casale2006}), whose proof follows from \cite[Theorem~III.4.1]{Malgrange2005}.

\begin{lemma}\label{lem:analytic-existence}
Let $\mathscr E\subset J_\ell^*(Y,Z)$ be an involutive equation.
For every $v\in\mathscr E$, there is a holomorphic local solution
$g$ with $\jet_{\mathsf s(v)}^\ell g=v$.
\end{lemma}

%\begin{lemma}\label{lem:analytic-existence}
%Let $\mathscr E\subset J_\ell^*(Y,Z)$ be an involutive equation.
%For every $v\in\mathscr E$ there is a holomorphic local solution $g$ with
%$\jet_{\mathsf s(v)}^\ell g=v$.
%\end{lemma}

%\begin{proof}
%Since $\mathscr E$ is smooth, the graded pieces of $\mathcal M_{\mathscr E}$ are locally free and its fibers are $\ell$-acyclic, and $\pr^1\mathscr E\to\mathscr E$ is surjective,
%\cite[Theorem~II.3.8]{Malgrange2005} applies. It shows that every
%prolongation $\pr^m\mathscr E$ is smooth and that every projection
%$\pr^{m+1}\mathscr E\to\pr^m\mathscr E$ is surjective. Hence every
%$w\in\pr^m\mathscr E$ lying over $v$ lifts to $\pr^{m+q}\mathscr E$ for all
%$q\geq1$, so $v$ is the $\ell$-jet of a compatible sequence of jets of all orders, that is, of a formal solution. By
%\cite[Theorem~III.4.1]{Malgrange2005}, there exists a holomorphic local solution $g$ with
%$\jet_{\mathsf s(v)}^\ell g=v$. Its first derivative is invertible,
%because $v\in J_\ell^*(Y,Z)$, so $g$ is a local biholomorphism.
%\end{proof}

\subsection{Uniform involutivity and transport of jet equations}
Let $Y$ be a smooth complex
algebraic variety of dimension $d$ and let $\sigma=(D_1,D_2)$ be
an algebraic ordered pair of tangent subbundles on $Y$. Then $J_k^*(Y,Y)$ is a smooth algebraic variety of finite type. 
For $k\geq\ell\geq1$ the truncation
$\pi_{k,\ell}\colon J_k^*(Y,Y)\to J_\ell^*(Y,Y)$ is an affine bundle. In particular, $\pi_{k,\ell}$ is an affine morphism.

Let $\mathcal I_{k,\ell}$ be the kernel of $\OO_{J_\ell^*(Y,Y)}
 \rightarrow(\pi_{k,\ell})_*\OO_{\revnotation{R_k(\sigma,\sigma)}}$ for $k\geq\ell\geq1$.
This is the ideal of the scheme-theoretic image of $\revnotation{R_k(\sigma,\sigma)}$ under
$\pi_{k,\ell}$. Now $\revnotation{R_k(\sigma,\sigma)}\subset J_k^*(Y,Y)$ is closed, and
$\pi_{k,\ell}$ is affine. Then the sheaf $(\pi_{k,\ell})_*\OO_{\revnotation{R_k(\sigma,\sigma)}}$ is
quasi-coherent. It follows that $\mathcal I_{k,\ell}$ is quasi-coherent and
thus coherent on the Noetherian scheme $J_\ell^*(Y,Y)$.

As $\pi_{k+1,k}$ sends
$\revnotation{R_{k+1}(\sigma,\sigma)}=\pr^1\revnotation{R_k(\sigma,\sigma)}$ into $\revnotation{R_k(\sigma,\sigma)}$,
 and we have $\pi_{k+1,\ell}=\pi_{k,\ell}\circ\pi_{k+1,k}$,  hence a
function that vanishes on the image of $\revnotation{R_k(\sigma,\sigma)}$ also vanishes on the
image of $\revnotation{R_{k+1}(\sigma,\sigma)}$. This implies that
for fixed $\ell$ the ideals form an ascending chain
$\mathcal I_{k,\ell}\subset\mathcal I_{k+1,\ell}$. 
By the Noetherian property, the chain
stabilizes at a finite length. Denote by $\overline R_\ell$ the closed subscheme of
$J_\ell^*(Y,Y)$ defined by its stationary value. 

\begin{theorem}\label{thm:malgrange}
For every $d\geq1$ there is an integer $m_{\mathrm{alg}}(1,d)\geq1$ satisfying
the following property. Let $Y$ be a smooth connected complex algebraic variety of dimension $d$.
Let $\sigma$ be an algebraic ordered pair of tangent
subbundles on $Y$. 
Then there are integers
$1\leq\ell\leq k\leq m_{\mathrm{alg}}(1,d)$ and a dense Zariski open
subset $V\subset Y$ such that $\overline R_\ell|_{V\times V}$ is
involutive and truncation induces a smooth surjection
\[
 \pi_{k,\ell}\colon \revnotation{R_k(\sigma,\sigma)}|_{V\times V}
 \longrightarrow\overline R_\ell|_{V\times V}
 \subset J_\ell^*(V,V).
\]
\end{theorem}

\begin{proof}
By Section~\ref{subsec:source}, $\revnotation{R_1(\sigma,\sigma)}$ is a strict subgroupoid of
$J_1^*(Y,Y)$, and $\revnotation{R_k(\sigma,\sigma)}$ is its $(k-1)$-st prolongation. We apply
\cite[Theorems~1.4 and~1.5]{Malgrange2017} to $\revnotation{R_1(\sigma,\sigma)}$. They give
integers $\ell\leq k$, bounded by $m_{\mathrm{alg}}(1,d)$, and a dense
Zariski open subset $V\subset Y$ such that over $V\times V$ the
equation $\overline R_\ell$ is involutive and coincides with the
scheme-theoretic image of $\revnotation{R_k(\sigma,\sigma)}$. 
By \cite[Section~1.1.1(b)]{Malgrange2017}, we may shrink $V$ so that  $\pi_{k,\ell}\colon \revnotation{R_k(\sigma,\sigma)}|_{V\times V}
 \longrightarrow\overline R_\ell|_{V\times V}$ is a smooth surjection.
\end{proof}

A local section $f$ of $\mathsf s\colon R_{k+1}(\sigma,\sigma')\to Y$ is usually not holonomic. In this section, we will use it to produce a holonomic section.
In the proof of
\cite[Lemma~1.9]{Malgrange2017}, Malgrange uses the action of
$(\ell+1)$-jets to compare the acyclicity of symbols. We use the same
action to compare the first prolongations of the two equations as analytic
subspaces.

\begin{proposition}\label{prop:transport}
Let $Y$ and $Z$ be complex manifolds of dimension $d$. Let $\sigma$ be an
analytic ordered pair of tangent subbundles on $Y$, and let $O\subset Y$
be an open neighborhood of a point $y$. Suppose that truncation induces a
smooth surjection
\[
 \revnotation{R_k(\sigma,\sigma)}|_{O\times O}
 \longrightarrow\overline R_\ell\subset J_\ell^*(O,O),
 \qquad 1\leq\ell\leq k,
\]
onto an involutive equation $\overline R_\ell$. Let $\sigma'$ be an
analytic ordered pair of tangent subbundles on $Z$ with the same ranks as
$\sigma$, and let $f\colon O\to R_{k+1}(\sigma,\sigma')$ be a holomorphic
section of $\mathsf s$. If  $d(\mathsf t\circ f)_y: T_y Y\rightarrow T_{\mathsf t(f(y))} Z$ is invertible, then there is a biholomorphic germ
$g\colon(Y,y)\to\revnotation{(Z,(\mathsf t\circ f)(y))}$ such that
$g^*\sigma'=\sigma$ and $\jet_y^\ell g=\pi_{k+1,\ell}(f(y))$.
\end{proposition}

\begin{proof}
Since $\revnotation{d(\mathsf t\circ f)_y}$ is invertible, after shrinking $O$ we may assume that
\revnotation{$\mathsf t\circ f$} is a biholomorphism of $O$ onto an open subset $O'\subset Z$. The
hypotheses are preserved by this shrinking. We restrict $\sigma$ to $O$ and
$\sigma'$ to $O'$. Put $\revnotation{f_j\coloneqq \pi_{k+1,j}\circ f}$ for $1\leq j\leq k+1$.
Because $f$ takes values in $R_{k+1}(\sigma,\sigma')=\pr^1R_k(\sigma,\sigma')$, $f_j(O)$ is contained in $R_j(\sigma,\sigma')$. Define
\[
 \tau_j\colon J_j^*(O,O)\xrightarrow{\ \sim\ }J_j^*(O,O'),
 \qquad \revnotation{\tau_j(v)\coloneqq f_j\bigl(\mathsf t(v)\bigr)\circ v}.
\]
At order zero the corresponding map is
$\tau_0(y_1,y_2)\coloneqq(y_1,(\mathsf t\circ f)(y_2))$.
For $j\geq1$ the inverse sends $v'$ to $f_j(y_2)^{-1}\circ v'$, where
$\revnotation{y_2\coloneqq(\mathsf t\circ f)^{-1}(\mathsf t(v'))}$. It follows that
$\tau_j(\revnotation{R_j(\sigma,\sigma)})=R_j(\sigma,\sigma')$ as analytic subspaces for
$j\leq k$. Hence
$\revnotation{\tau_\ell(\overline R_\ell)}$ is smooth,
$R_k(\sigma,\sigma')=\tau_k(\revnotation{R_k(\sigma,\sigma)})\to\revnotation{\tau_\ell(\overline R_\ell)}$ is a smooth
surjection, and $\revnotation{\tau_\ell(\overline R_\ell)}\subset R_\ell(\sigma,\sigma')$, because
$\overline R_\ell\subset \revnotation{R_\ell(\sigma,\sigma)}$. It remains to show that
$\revnotation{\tau_\ell(\overline R_\ell)}$ is involutive.

The map $\tau_\ell$ may not commute with total derivatives, because
$f$ need not be holonomic. To compensate, we fix $y_2\in O$ and a biholomorphic germ
$h_2\colon(Y,y_2)\to(Z,\revnotation{(\mathsf t\circ f)(y_2)})$ with
$\jet_{y_2}^{k+1}h_2=f(y_2)$. Choose a representative $h_2\colon U\xrightarrow{\sim}U'$ of this germ,
with $U\subset O$ and $U'\subset O'$. 
For $1\leq j\leq k+1$, define a map $\mathsf H_j\colon J_j^*(O,U)\to J_j^*(O,U')$ by
$\mathsf H_j(v)\coloneqq\jet^j_{\mathsf t(v)}h_2\circ v$. Then $\mathsf{H}_j|_{\mathsf{t}^{-1}(y_2)}=\tau_j|_{\mathsf{t}^{-1}(y_2)}$. For $\zeta\in\overline R_\ell$ with
$\mathsf t(\zeta)=y_2$, the differential $(d\mathsf H_\ell)_\zeta$ depends
only on $f_{\ell+1}(y_2)$. It induces a holomorphic isomorphism $T(J_\ell^*(O,O))|_{\overline R_\ell}\cong T(J_\ell^*(O,O'))|_{\revnotation{\tau_\ell(\overline R_\ell)}}$.

We claim that
\begin{equation}\label{eq:projected-tangent}
 \revnotation{(d\mathsf H_\ell)_\zeta}\bigl(T_\zeta\overline R_\ell\bigr)
 =T_{\tau_\ell(\zeta)}\revnotation{\bigl(\tau_\ell(\overline R_\ell)\bigr)}.
\end{equation}
Since
$\jet^{k+1}_{y_2}h_2=f(y_2)\in\pr^1R_k(\sigma,\sigma')$, we have
$(\jet^kh_2)^*\mathcal I_{R_k(\sigma,\sigma')}\subset\mm_{y_2}^2$ by definition of prolongation. Let
$\revnotation{T_\epsilon\coloneqq\operatorname{Spec}(\C[\epsilon]/(\epsilon^2))}$ and let $v_\epsilon$
be a $T_\epsilon$-point of $J_k^*(O,O)$ \revnotation{whose reduction has target $y_2$}. Then
$\revnotation{(\mathsf t\circ v_\epsilon)^*}\mm_{y_2}\subset(\epsilon)$, so
$\revnotation{(\mathsf t\circ v_\epsilon)^*}\mm_{y_2}^2=0$, and therefore
$\jet^k_{\revnotation{\mathsf t\circ v_\epsilon}}h_2\in R_k(\sigma,\sigma')(T_\epsilon)$.
By \eqref{eq:preservation-defect}, the jet
$u_\epsilon\coloneqq\jet^k_{\mathsf t\circ v_\epsilon}h_2
\in R_k(\sigma,\sigma')(T_\epsilon)$ satisfies
 $\left.(u_\epsilon^*\sigma')\right|_{\Gamma_{\mathsf t\circ v_\epsilon}^{(k-1)}}
 =
 \left.\sigma\right|_{\Gamma_{\mathsf t\circ v_\epsilon}^{(k-1)}}$.
Since $\mathsf H_k(v_\epsilon)=u_\epsilon\circ v_\epsilon$, we obtain
\[
\begin{aligned}
 \left.(\mathsf H_k(v_\epsilon)^*\sigma')\right|_{\Gamma_{\mathsf s\circ v_\epsilon}^{(k-1)}}
 =v_\epsilon^*\!\left(
   \left.(u_\epsilon^*\sigma')\right|_{\Gamma_{\mathsf t\circ v_\epsilon}^{(k-1)}}
   \right)
 =v_\epsilon^*\!\left(
   \left.\sigma\right|_{\Gamma_{\mathsf t\circ v_\epsilon}^{(k-1)}}
   \right)
 =\left.(v_\epsilon^*\sigma)\right|_{\Gamma_{\mathsf s\circ v_\epsilon}^{(k-1)}}.
\end{aligned}
\]
Comparing both sides with
$\left.\sigma\right|_{\Gamma_{\mathsf s\circ v_\epsilon}^{(k-1)}}$
and applying \eqref{eq:preservation-defect} gives
\[
 v_\epsilon\in \revnotation{R_k(\sigma,\sigma)}(T_\epsilon)
 \quad\Longleftrightarrow\quad
 \revnotation{\mathsf H_k}(v_\epsilon)\in R_k(\sigma,\sigma')(T_\epsilon).
\]
Taking $T_\epsilon$-points over a fixed $v\in \revnotation{R_k(\sigma,\sigma)}$ with
$\mathsf t(v)=y_2$ shows that
$(d\revnotation{\mathsf H_k})_v(T_v\revnotation{R_k(\sigma,\sigma)})=T_{\tau_k(v)}R_k(\sigma,\sigma')$. 
Take a lift $v\in \revnotation{R_k(\sigma,\sigma)}$ of $\zeta$. Both $R_k(\sigma, \sigma)\rightarrow\overline{R}_\ell$ and $\tau_k(R_k(\sigma, \sigma))\rightarrow\tau_\ell\overline{R}_\ell$ are submersions. Then \eqref{eq:projected-tangent} follows from the equality $\pi_{k,\ell}\revnotation{\mathsf H_k}=\mathsf H_\ell\pi_{k,\ell}$.

Next we compare the first prolongations.
Recall from
Section~\ref{subsec:source} that, since $\overline R_\ell$ and
$\revnotation{\tau_\ell(\overline R_\ell)}$ are smooth, $\pr^1\overline R_\ell$ is the zero scheme of
the bundle map
\[
 \Phi(w)\colon T_{y_1}Y\xrightarrow{\,d(\jet^\ell g)_{y_1}\,}
 T_\zeta J_\ell^*(O,O)\longrightarrow
 T_\zeta J_\ell^*(O,O)/T_\zeta\overline R_\ell,
\]
for $\revnotation{w\coloneqq \jet_{y_1}^{\ell+1}g}$ lying over $\revnotation{\zeta\coloneqq \jet_{y_1}^\ell g}$, and
similarly for $\revnotation{\tau_\ell(\overline R_\ell)}$. Let $y_2:=g(y_1)=\mathsf t(w)$. Choose a biholomorphic germ
$h_2\colon (Y,y_2)\to (Z,(\mathsf t\circ f)(y_2))$
 such that $\jet_{y_2}^{k+1}h_2=f_{k+1}(y_2)=f(y_2)$. Since
$\jet_{y_2}^{\ell+1}h_2=f_{\ell+1}(y_2)$, we have
\[
 \revnotation{(d\mathsf H_\ell)_\zeta}\circ d(\jet^\ell g)_{y_1}
 =d\bigl(\jet^\ell(h_2\circ g)\bigr)_{y_1},
 \qquad
 \tau_{\ell+1}(w)=\jet_{y_1}^{\ell+1}(h_2\circ g).
\]
Let $\overline{(d\mathsf H_\ell)_\zeta}$ denote the induced map on normal
spaces. 
For every $\xi\in T_{y_1}Y$, we have
\[
\begin{aligned}
 \overline{(d\mathsf H_\ell)_\zeta}\bigl(\Phi(w)(\xi)\bigr)
 =\bigl[(d\mathsf H_\ell)_\zeta\,d(\jet^\ell g)_{y_1}(\xi)\bigr]
 =\bigl[d(\jet^\ell(h_2\circ g))_{y_1}(\xi)\bigr]
 =\Phi'(\tau_{\ell+1}(w))(\xi).
\end{aligned}
\]
Here brackets denote the class in the target normal space, and the last
equality follows from $\tau_{\ell+1}(w)=\jet_{y_1}^{\ell+1}(h_2\circ g)$.
Hence $(d\mathsf H_\ell)_\zeta$
induces an isomorphism of quotient spaces
\[
 \frac{T_\zeta J_\ell^*(O,O)}{T_\zeta\overline R_\ell}
 \xrightarrow{\ \sim\ }
 \frac{T_{\tau_\ell(\zeta)}J_\ell^*(O,O')}
      {T_{\tau_\ell(\zeta)}\bigl(\tau_\ell(\overline R_\ell)\bigr)},
\]
which sends $\Phi(w)$
to $\Phi'(\tau_{\ell+1}(w))$ for every $w$. 
It follows that the biholomorphism
$\tau_{\ell+1}: \pi_{\ell+1,\ell}^{-1}(\overline R_\ell)\xrightarrow{\cong}\pi_{\ell+1,\ell}^{-1}(\revnotation{\tau_\ell(\overline R_\ell)})$ sends the zero scheme of $\Phi$
onto that of $\Phi'$. In other words, we have
\[
 \tau_{\ell+1}\colon\pr^1\overline R_\ell
 \xrightarrow{\ \sim\ }\pr^1\revnotation{\bigl(\tau_\ell(\overline R_\ell)\bigr)} .
\]
Note that $\tau_{\ell+1}$ commutes with truncation. Since $\pr^1\overline R_\ell\to\overline R_\ell$ is a smooth submersion, so is
$\pr^1\revnotation{\bigl(\tau_\ell(\overline R_\ell)\bigr)}\to\revnotation{\tau_\ell(\overline R_\ell)}$.

Now let us compare the characteristic modules. Let $\zeta\in\overline R_\ell$ with
$y_1\coloneqq\mathsf s(\zeta)$ and $y_2\coloneqq\mathsf t(\zeta)$. The fiber of
$\pi_{\ell,\ell-1}$ through $\zeta$ lies in $\mathsf t^{-1}(y_2)$, where $\tau_\ell$ is
composition with the fixed jet $f_\ell(y_2)$. Such a composition changes the top-order
coefficients through the linear part
$\mathsf d_{f_1(y_2)}\colon T_{y_2}Y\to T_{(\mathsf t\circ f)(y_2)}Z$ of $f_\ell(y_2)$. 
Hence $(d\tau_\ell)_\zeta$ maps $V_\ell(\zeta)\simeq\operatorname{Sym}^\ell T^*_{y_1}Y\otimes T_{y_2}Y$
onto $V_\ell(\tau_\ell(\zeta))$ by $\beta\otimes w\mapsto\beta\otimes\mathsf d_{f_1(y_2)}(w)$,
and the isomorphism of relative cotangent bundles induced by $\tau_\ell$ is
$P\otimes\lambda'\mapsto P\otimes(\lambda'\circ\mathsf d_{f_1(y_2)})$ at $\zeta$. Since
$\mathsf s\circ\tau_\ell=\mathsf s$ and $\mathsf d_{f_1(y_2)}$ depends holomorphically on
$\zeta$, the same formula in all degrees defines an isomorphism of graded
$\mathcal S_{\overline R_\ell}$-modules
\[
 \Theta\colon
 \tau_\ell^*\bigl(\mathcal S_{\tau_\ell(\overline R_\ell)}\otimes\mathsf t^*\Omega^1_Z\bigr)
 \xrightarrow{\ \sim\ }\mathcal S_{\overline R_\ell}\otimes\mathsf t^*\Omega^1_Y .
\]
By the chain rule, $\Theta(\tau_\ell^*\delta F')=\delta(F'\circ\tau_\ell)$ for local functions
$F'$ on $J_\ell^*(O,O')$. And $F'\circ\tau_\ell$ runs through local generators of the ideal
of $\overline R_\ell$, when $F'$ runs through local generators of the ideal of
$\tau_\ell(\overline R_\ell)$. Hence, $\Theta$ maps
$\tau_\ell^*\mathcal N_{\tau_\ell(\overline R_\ell),\ell}$ onto $\mathcal N_{\overline R_\ell,\ell}$. It induces an isomorphism of graded $\mathcal S_{\overline R_\ell}$-modules
$\tau_\ell^*\mathcal M_{\tau_\ell(\overline R_\ell)}\simeq\mathcal M_{\overline R_\ell}$. At
$\zeta$ it is an isomorphism of graded $\operatorname{Sym}T_{y_1}Y$-modules
$\mathcal M_{\tau_\ell(\overline R_\ell)}(\tau_\ell(\zeta))\simeq\mathcal M_{\overline R_\ell}(\zeta)$,
so it respects the Koszul complexes. Then condition (iii) for $\tau_\ell(\overline R_\ell)$ follows from that condition for 
$\overline R_\ell$. The smoothness of  $\tau_\ell(\overline R_\ell)$ gives condition (i) for it.
Since $\tau_{\ell+1}$, $\tau_\ell$
identify $\pr^1\bigl(\tau_\ell(\overline R_\ell)\bigr)\to\tau_\ell(\overline R_\ell)$ with the
smooth surjection $\pr^1\overline R_\ell\to\overline R_\ell$, condition (ii) for $\tau_\ell(\overline R_\ell)$ holds too. So we can conclude that $\tau_\ell(\overline R_\ell)$
is involutive.

Now $\jet^k_y\id\in R_k(\sigma,\sigma)|_{O\times O}$, so $\jet^\ell_y\id\in\overline R_\ell$ and
$f_\ell(y)=\tau_\ell(\jet^\ell_y\id)\in\tau_\ell(\overline R_\ell)$.
Lemma~\ref{lem:analytic-existence} gives a local solution $g$ of $\tau_\ell(\overline R_\ell)$
with $\jet_y^\ell g=f_\ell(y)=\pi_{k+1,\ell}(f(y))$. It is a biholomorphic germ
$(Y,y)\to(Z,(\mathsf t\circ f)(y))$. Since $\jet^\ell g$ takes values in
$\tau_\ell(\overline R_\ell)\subset R_\ell(\sigma,\sigma')$ and $\ell\geq1$,
\eqref{eq:preservation-defect} gives $g^*\sigma'=\sigma$ near $y$.
\end{proof}

\section{Finite jets and analytic equivalence}\label{sec:frames}

\subsection{Finite neighborhoods and universal families}\label{subsec:finite-neighborhoods}
Let $C\subset X$ be a reduced closed curve. The nilradical of
$\OO_{(C/X)_k}$ is $\revnotation{\mathcal J_{C,k}\coloneqq \mathcal I_C/\mathcal I_C^{k+1}}$, and
\[
 \OO_{(C/X)_k}/\mathcal J_{C,k}^{\ell+1}
 \simeq\OO_{(C/X)_\ell}\qquad(0\leq\ell\leq k).
\]
Hence for $k\geq1$ an isomorphism $\eta\colon(C/X)_k\to(C'/X')_k$ induces
isomorphisms of all lower neighborhoods, and an isomorphism
\[
 \eta_0^*(\mathcal I_{C'}/\mathcal I_{C'}^2)
 \xrightarrow{\ \sim\ }\mathcal J_{C,k}/\mathcal J_{C,k}^2
 =\mathcal I_C/\mathcal I_C^2 .
\]
Now suppose that $C$ is a smooth standard rational curve and $n:=\dim X=\dim X'$.
The reduction $\eta_0\colon C\to C'$ is an isomorphism of
complex spaces. Thus $C'\simeq\PP^1$ is a submanifold of $X'$
and $\mathcal I_{C'}/\mathcal I_{C'}^2$ is its conormal bundle. Dualizing the
displayed isomorphism, we obtain
\begin{equation}\label{eq:forced-normal-bundle}
 \OO(1)^{\oplus p}\oplus\OO^{\oplus(n-1-p)}
 \simeq N_{C/X}\xrightarrow[\ \sim\ ]{\ d_N\eta\ }\eta_0^*N_{C'/X'}.
\end{equation}
In particular $C'$ is free and standard. If $p>0$, both normal bundles are
separating in the sense of \eqref{eq:intro-separating}.

\begin{lemma}\label{lem:transfer-continuation}
Let $H\xleftarrow{\rho}U\xrightarrow{\mu}X$ and
$H'\xleftarrow{\rho'}U'\xrightarrow{\mu'}X'$ be free families of smooth
rational curves, and put $\sigma=(\ker d\rho,\ker d\mu)$ and
$\sigma'=(\ker d\rho',\ker d\mu')$. Fix $u_0\in U$ and $u'_0\in U'$, and
write $h=\rho(u_0)$, $h'=\rho'(u'_0)$, $C=\mu(U_h)$ and $C'=\mu'(U'_{h'})$. Then 
\begin{enumerate}
\item An isomorphism $\eta\colon(C/X)_k\to(C'/X')_k$ with $k\geq1$ and
$\eta_0(\mu(u_0))=\mu'(u'_0)$ induces an element $v\in R_k(\sigma,\sigma')$
with $\mathsf s(v)=u_0$ and $\mathsf t(v)=u'_0$.
\item Suppose that the members of both families have separating normal
bundles. A biholomorphic germ $g\colon(U,u_0)\to(U',u'_0)$ with
$g^*\sigma'=\sigma$ induces an equivalence
$\varphi\colon(C/X)_{\an}\to(C'/X')_{\an}$. 
%If $\jet_{u_0}^1g=\pi_{k,1}(v)$ for the jet $v$ of \textup{(i)}, then
%$\varphi|_C=\eta_0$ and $d_N\varphi=d_N\eta\colon N_{C/X}\rightarrow \eta_0^*N_{C'/X'}$.
\end{enumerate}
\end{lemma}

\begin{proof}
\textup{(i)} By \cite[Lemma~3.3]{Hwang2021}, $\eta$ induces isomorphisms
$\eta_H\colon(h/H)_k\to(h'/H')_k$ and
$\eta_U\colon(U_h/U)_k\to(U'_{h'}/U')_k$ with
$\rho'\eta_U=\eta_H\rho$ and $\mu'\eta_U=\eta\mu$. Furthermore, $\mu'((\eta_U)_0(u_0))=\eta_0(\mu(u_0))=\mu'(u'_0)$, implying $(\eta_U)_0(u_0)=u'_0$. The restriction of $\eta_U$ gives an isomorphism  $(u_0/U)_k\to(u'_0/U')_k$. Take a biholomorphic map of germs $g_U: (U, u_0)\rightarrow (U', u'_0)$ representing this isomorphism. Then $d(\rho'g_U)|_{\ker d\rho}\equiv0$ and
$d(\mu'g_U)|_{\ker d\mu}\equiv0$ modulo $\mm_{u_0}^k$. That is,
$dg_U$ maps each of $\ker d\rho$, $\ker d\mu$ into the corresponding
subbundle of $\sigma'$ modulo $\mm_{u_0}^k$. 
By
\eqref{eq:preservation-defect}, $v:=\jet_{u_0}^kg_U$ lies in
$R_k(\sigma,\sigma')$, and $\mathsf s(v)=u_0$, $\mathsf t(v)=u'_0$.

\textup{(ii)} The existence of $g$ implies that $\dim U=\dim U'$ and
$\rk\ker d\mu=\rk\ker d\mu'$. Denote by $p:=\rk\ker d\mu$. By
Lemma~\ref{lem-universal}, we have $\ker d\rho\cap\ker d\mu=0$.
So
\[
 \iota\colon U\longrightarrow\operatorname{Gr}_p(T_H),\qquad
 \iota(u)=d\rho_u(\ker d\mu_u),
\]
is well-defined. And we can define $\iota'$ in the same way.  By Lemma~\ref{lem-universal} again,
$\iota(u)$ is the kernel of the evaluation
$\operatorname{ev}_u\colon T_hH\to(N_{C/X})_{\mu(u)}$ for $u\in U_h$, where
$T_hH\simeq H^0(C,N_{C/X})$. Since $\iota(u)\subset T_{\rho(u)}H$, the map
$\iota$ is injective if and only if its restriction to every fiber is injective. By \eqref{eq:intro-separating}, the latter is exactly the
separation property. The same holds for $\iota'$. Thus the two families
satisfy \cite[Definition~3.1]{Hwang2019}. Since $g$ preserves both
subbundles, by \cite[Proposition~3.3]{Hwang2019} we can extend $g$ to a
biholomorphism $\widetilde g$ near the whole fiber $U_h$. Moreover, $\widetilde{g}$ induces germs
$\psi\colon(H,h)\to(H',h')$ and
$\varphi\colon(C/X)_{\an}\to(C'/X')_{\an}$ such that
$\rho'\widetilde g=\psi\rho$ and $\varphi\mu=\mu'\widetilde g$.
Since $\widetilde g$ preserves $\ker d\mu$, we have
\begin{equation}\label{eq:iota-equivariance}
 \iota'\circ\widetilde g=\operatorname{Gr}_p(d\psi)\circ\iota .
\end{equation}

%Now suppose that $\jet_{u_0}^1g=\pi_{k,1}(v)$. Then $dg_{u_0}=d(\eta_U)_{u_0}$.
%Since $\rho'g=\psi\rho$ and $\rho'\eta_U=\eta_H\rho$, we have
%$d\psi_h\circ d\rho_{u_0}=d(\eta_H)_h\circ d\rho_{u_0}$. Since
%$d\rho_{u_0}$ is surjective, $d\psi_h=d(\eta_H)_h$. Take $u\in U_h$. Set $u':=(\eta_U)_0(u)$, $x:=\mu(u)$ and $x':=\mu'(u')$. Let $\operatorname{ev}'_{u'}$ be the
%evaluation for $C'$. For $\xi\in T_uU$ and $\xi':=d\eta_U(\xi)\in T_{u'}U'$, we have
%\begin{eqnarray*}
%\operatorname{ev}_u(d\rho\,\xi)=\operatorname{pr}(d\mu\,\xi), \operatorname{ev}'_{u'}\bigl(d\rho'_{u'}(\xi')\bigr)
%=\operatorname{pr}'_{x'}\bigl(d\mu'_{u'}(\xi')\bigr)
%\end{eqnarray*}
%Since $\rho'\eta_U=\eta_H\rho$ and $\mu'\eta_U=\eta\mu$, we know from the surjectivity of $d\rho_u$ that
%\begin{equation}\label{eq:ev-eta}
% \operatorname{ev}'_{u'}\circ d(\eta_H)_h
 %=(d_N\eta)_x\circ\operatorname{ev}_u .
%\end{equation}
%Since $(d_N\eta)_x$ is an isomorphism, we have
%$d(\eta_H)_h(\iota(u))=\iota'(u')$. By \eqref{eq:iota-equivariance} and
%$d\psi_h=d(\eta_H)_h$, we conclude
%$\iota'(\widetilde g(u))=\iota'(u')$. The point $\widetilde g(u)$ lies in
%$U'_{h'}$, because $\psi(h)=h'$. By injectivity of $\iota'$, we get
%$\widetilde g(u)=u'$. Then $\varphi(\mu(u))=\mu'(u')=\eta_0(\mu(u))$, which
%shows $\varphi|_C=\eta_0$. Similarly, since $\varphi\mu=\mu'\widetilde g$ we have
%\[
% (d_N\varphi)_x\operatorname{ev}_u
% =\operatorname{ev}'_{u'}d\psi_h
% =(d_N\eta)_x\operatorname{ev}_u.
%\] 
%Since $N_{C/X}$ is globally generated, the evaluation map is surjective and $d_N\varphi=d_N\eta$.
\end{proof}

\subsection{Frame maps and local equivalence from a finite jet}\label{subsec:distribution-frames}

Let $Y$ be a complex manifold of dimension $d$. Let $\sigma\coloneqq (D_1,D_2)$ be an ordered pair of tangent subbundles of $Y$ such that $D_{1,y}\cap D_{2,y}=0$ at every point $y\in Y$. Let $e_1$ and $e_2$ be the ranks of $D_1$ and $D_2$, respectively. Let $\pi_Y\colon P_{r+1}(Y)\to Y$ be the bundle of $(r+1)$-frames. Its fiber
over $y$ consists of the isomorphisms
$\theta\colon(0/\C^d)_{r+1}\xrightarrow{\sim}(y/Y)_{r+1}$. The group
$\revnotation{G_{r+1}\coloneqq J_{r+1}^*(\C^d,\C^d)_{0,0}}$ acts on the right by composition $\theta\circ\gamma$. 
For the construction of the frame map, we fix the integers $d, e_1, e_2$ and $r$. In particular, $e_1+e_2\leq d$.

The $r$-jets of vector fields at the origin $0\in\mathbb{C}^d$ form the free module $\mathcal A_r^d$, where $\mathcal A_r\coloneqq\C[t_1,\dots,t_d]/(t_1,\dots,t_d)^{r+1}$.
An $(r+1)$-frame $\theta$ identifies $D_i|_{(y/Y)_r}$ with an
$\mathcal A_r$-submodule of rank $e_i$ of $\mathcal A_r^d$. For a biholomorphic germ $g\colon(\C^d,0)\to(\C^d,0)$ and a germ of
a vector field $w$ at $0$, denote by $g_*w\coloneqq(dg\cdot w)\circ g^{-1}$. Its $r$-jet
depends only on $\jet_0^{r+1}g$ and $\jet_0^rw$.
This gives a linear representation of $G_{r+1}$ on $\revnotation{\mathcal A_r^d}$.

Let $Q_r$ be the set of $(\mathcal{V}_1, \mathcal{V}_2)$ such that each $\mathcal{V}_i$ is a free direct summand of $\mathcal A_r^d$ of
$\mathcal A_r$-ranks $e_i$, and $\mathcal V_1(0)\cap\mathcal V_2(0)=0$, where $\mathcal V_i(0)$ is the image of $\mathcal V_i$ in
the quotient $\mathcal A_r^d/(t_1,\dots,t_d)\mathcal A_r^d$.
The Pl\"ucker and Segre embeddings then give a $G_{r+1}$-equivariant locally closed immersion $Q_r\hookrightarrow\PP(E_r)$, where
\begin{eqnarray}\label{eqn-Er}
E_r\coloneqq\bigotimes_{i=1}^2
       \bigwedge\nolimits_\C^{e_i\binom{d+r}{d}}\mathcal A_r^d.
\end{eqnarray}

Define the holomorphic \emph{frame map} as
\[
 q_{r,\sigma}\colon P_{r+1}(Y)\longrightarrow Q_r,
 \qquad\theta\longmapsto\jet_0^r(\theta^*\sigma).
\]
The frame map $q_{r, \sigma}$ is algebraic, if moreover $(Y,\sigma)$ is algebraic. For frames
$\theta$ on $Y$ and $\theta'$ on $Z$, with $\sigma'$ on $Z$ of the same
ranks, we have
\[
 q_{r,\sigma}(\revnotation{\theta\circ\gamma})=\gamma^*q_{r,\sigma}(\theta),
 \qquad
 q_{r,\sigma}(\theta)=q_{r,\sigma'}(\theta')
 \iff\theta'\circ\theta^{-1}\in R_{r+1}(\sigma,\sigma').
\]
The first identity holds because $(\theta\gamma)^*\sigma=\gamma^*(\theta^*\sigma)$,
where the action $\gamma^*$ on $\revnotation{\mathcal A_r^d}$ is induced by $(\gamma^{-1})_*$.
The second is \eqref{eq:preservation-defect} for $k=r+1$ applied to the jet
$\theta'\theta^{-1}$. These constructions also apply to relative frames of
smooth algebraic families. For $e\geq1$ we set
\begin{eqnarray}\label{eqn: W(r, d)}
W_{r,e}\coloneqq H^0(\PP(E_r),\OO_{\PP(E_r)}(e)).
\end{eqnarray}

Let $\mathcal L$ be a line bundle on a complex manifold $Y$, and let
$J^j(\mathcal L)$ be the bundle of $j$-jets of local sections, with fiber
$\mathcal L_y/\mm_y^{j+1}\mathcal L_y$ at $y$.

\begin{lemma}\label{lem:finite-sections}
Let $Y$ be a connected complex manifold, $\mathcal L$ a holomorphic line
bundle on $Y$ and $W\to H^0(Y,\mathcal L)$ a linear map from a vector space of dimension $e_W$. Let $W_0$ be its kernel. Then there is a dense open
subset of $Y$ on which
\begin{eqnarray}\label{eqn-W0}
\ker\bigl(W\longrightarrow J^{e_W-1}(\mathcal L)|_y\bigr)=W_0,
\end{eqnarray}
and the locus where the equality fails is a closed analytic subset.
\end{lemma}

\begin{proof}
Write $W_*:=W/W_0$ and $e_*:=\dim W_*$, so that $W_*$ embeds in
$H^0(Y,\mathcal L)$. 
The equality \eqref{eqn-W0} holds if and only if the linear map $W_*\to J^{e_W-1}(\mathcal L)|_y$ has the full rank $e_*$. The locus $F\subset Y$ where the rank is smaller
than $e_*$ is defined by the vanishing of all $e_*\times e_*$ minors. Hence, $F$
is a closed analytic subset of $Y$.

It remains to show that $F\neq Y$. If $e_*=0$, there is nothing to prove. If $e_*=1$, a generator of $W_*$ is regarded as a
nonzero section $\gamma\in H^0(Y, \mathcal{L})$. In this case, $F$ is contained in the zero locus of $\gamma$ and thus $F\neq Y$. 

Suppose $e_*\geq2$. On a coordinate chart trivializing $\mathcal L$, we write a basis of $W_*$ as holomorphic functions $u_1,\dots,u_{e_*}$. They are
linearly independent over $\C$ by the identity theorem. The meromorphic map $(u_1:\dots:u_{e_*})$ is therefore linearly
nondegenerate. By \cite[Proposition~4.5]{Fujimoto1985} the derivatives
of $(u_1,\dots,u_{e_*})$ of order at most $e_*-1$ have generic rank $e_*$.
Since $e_*-1\leq e_W-1$, the map $W_*\otimes\OO_Y\to J^{e_W-1}(\mathcal L)$
has rank $e_*$ at some point of the coordinate chart. Hence $F\neq Y$ in this case. This completes the proof.
\end{proof}

For algebraic families, we have the following result.

\begin{lemma}\label{lem:uniform-sections}
Let $\pi\colon Y\to S$ be a smooth morphism of algebraic schemes of finite
type. Let $\mathcal L$ be a line bundle on $Y$. Let $W\to H^0(Y,\mathcal L)$ be a
linear map from a finite-dimensional vector space $W$. Then there is an integer
$\nu\geq1$ such that for every closed point $s\in S$, every closed point
$y\in Y_s$ and every $w\in W$,
\[
 \jet_y^{\nu-1}(w|_{Y_s})=0
 \quad\Longrightarrow\quad
 w|_{Y_s}=0\text{ as a holomorphic germ at }y.
\]
\end{lemma}

\begin{proof}
Let $J^j_{Y/S}(\mathcal L)$ be the fiber bundle on $Y$ whose fiber at $y\in Y_s$ is the space of the $j$-jets on $Y_s$.
Define closed subsets
\[
B_j\coloneqq \{(y,w) | \jet_y^j(w|_{Y_{\pi(y)}})=0\}\subset Y\times W,\qquad j\geq0 .
\]
Since $Y\times W$ is Noetherian, the descending chain $B_0\supset B_1\supset\cdots$ stabilizes at a finite length. Let $\nu\geq 1$ be the integer such that $B_{\nu-1}=B_j$ for all $j\geq\nu-1$. If
$(y,w)\in B_{\nu-1}$ is a closed point with $y\in Y_s$, then $(y,w)\in B_j$ for all $j$.
Hence the germ of $w|_{Y_s}$ at $y$, expressed in a local trivialization,
lies in $\bigcap_{j\geq1}\mm^j_{Y_s,y}$, which is zero by Krull's
intersection theorem \cite[Tag~00IP]{StacksProject}. So the algebraic germ,
and hence the holomorphic germ, vanishes.
\end{proof}

\begin{lemma}\label{lem:target-regularity}
Fix $d,r,e$ and ranks $e_1,e_2$ with $e_1+e_2\leq d$. Define $W_{r, e}$ as in \eqref{eqn: W(r, d)}, and set $m:=\dim W_{r, e}$. Let
$\revnotation{\sigma'\coloneqq (D'_1,D'_2)}$ be an analytic pair of tangent subbundles of ranks
$e_1,e_2$ on a connected complex $d$-fold $Z$, with
$D'_{1,z}\cap D'_{2,z}=0$ for all $z\in Z$. Then there is a dense open subset
$V'(\sigma')\subset Z$ with closed analytic complement such that
\[
 \jet_{\theta'}^{m-1}(q_{r,\sigma'}^*P)=0
 \quad\Longrightarrow\quad
 q_{r,\sigma'}^*P=0\text{ on }P_{r+1}(Z)
\]
for every frame $\theta'$ over $V'(\sigma')$ and every $P\in W_{r,e}$. The
subset $V'(\sigma')$ depends only on $\sigma'$ and the fixed integers, and
it is Zariski open when $(Z,\sigma')$ is algebraic.
\end{lemma}

\begin{proof}
\revnotation{As a variety,}
$G_{r+1}$ is the product of $\operatorname{GL}_d(\C)$ and an affine space, so
it is connected. Since $Z$ is connected, so is the principal bundle
$\revnotation{P_{r+1}(Z)}$. 
Set
\[
 W_0'\coloneqq\ker\!\bigl(W_{r,e}\xrightarrow{q_{r,\sigma'}^*}
 H^0(P_{r+1}(Z),q_{r,\sigma'}^*\OO(e))\bigr) .
\]
Applying Lemma~\ref{lem:finite-sections} to the linear map $W_{r,e}\xrightarrow{q_{r,\sigma'}^*}
 H^0(P_{r+1}(Z),q_{r,\sigma'}^*\OO(e))$, we see that
\[
 \mathscr B'\coloneqq\bigl\{\theta\in P_{r+1}(Z):
 \ker\bigl[W_{r,e}\to J^{m-1}(q_{r,\sigma'}^*\OO(e))|_\theta\bigr]\supsetneq W_0'\bigr\}
\]
is a proper closed analytic subset. 
And on the dense open subset $P_{r+1}(Z)\setminus \mathscr{B}'$, the kernel of the jet
evaluation is $W_0'$. The space $W_{r,e}$ is $G_{r+1}$-stable, and the line bundle $\OO(e)$ is
$G_{r+1}$-linearized. Moreover, the map $\revnotation{q_{r,\sigma'}}$ is $G_{r+1}$-equivariant.
The right translation by
$\gamma\in G_{r+1}$ carries the jet evaluation at $\theta$ to that at
$\theta\cdot\gamma$ up to an automorphism of $W_{r,e}$. Thus $\mathscr B'$ is
$G_{r+1}$-invariant, so it is a union of fibers of $\pi_Z$. It follows that $O\cap\pi_Z(\mathscr B')=\vartheta^{-1}(\mathscr B') $ for a
local section $\vartheta\colon O\to\revnotation{P_{r+1}(Z)}$ of $\pi_Z$.
This is a closed analytic subset of $O$, and it is proper. 
Thus
$V'(\sigma')\coloneqq Z\setminus\pi_Z(\mathscr B')$ is dense with closed analytic
complement, and at every frame above it the kernel of the jet evaluation is
$W_0'$. This is the assertion.

In the algebraic case, the same minors as analytic case define the Zariski-closed subset $\mathscr B'$ of $P_{r+1}(Z)$. Since $\mathscr B'$ is
$G_{r+1}$-invariant, $\revnotation{P_{r+1}(Z)}\setminus\mathscr B'=\pi_Z^{-1}(Z\setminus\pi_Z(\mathscr B'))$ and thus
$V'(\sigma')=\pi_Z(\revnotation{P_{r+1}(Z)}\setminus\mathscr B')$. This set is Zariski
open because $\pi_Z$ is smooth, hence open.
\end{proof}

\begin{proposition}\label{prop:one-sided-jets}
Let $\revnotation{\sigma\coloneqq (D_1,D_2)}$ be an algebraic pair of tangent subbundles on a
smooth connected algebraic $d$-fold $Y$, and let $\revnotation{\sigma'\coloneqq (D'_1,D'_2)}$ be
an analytic pair of tangent subbundles, of the same ranks with $\sigma$, on a complex $d$-manifold $Z$. Assume
that both pairs have zero intersection at every point. Fix $y\in Y$,
$z\in Z$, and integers $1\leq\ell\leq k\leq r$, $e\geq1$ and $m\geq2$. Let
$\mathcal Z$ be the reduced closure of the image of
$q_{r,\sigma}: P_{r+1}(Y)\rightarrow\mathbb{P}(E_r)$. Suppose that the following hold.
\begin{enumerate}
\item Near $y$, truncation induces a smooth surjection
$\revnotation{R_k(\sigma,\sigma)}\to\overline R_\ell$ onto an involutive equation, as in
Proposition~\ref{prop:transport}.
\item The sheaf $\mathcal I_{\mathcal Z}(e)$ is globally generated, and
$q_{r,\sigma}\colon P_{r+1}(Y)\to\mathcal Z$ is smooth at every (r+1)-frame over
$y$, with values in $\mathcal Z^{\mathrm{sm}}$.
\item There is a frame $\theta'\in P_{r+1}(Z)$ over $z$ such that for every
$P\in H^0(\PP(E_r),\mathcal I_{\mathcal Z}(e))$
\begin{equation}\label{eq:target-jet-detection}
 \jet_{\theta'}^{m-1}(q_{r,\sigma'}^*P)=0
 \quad\Longrightarrow\quad
 q_{r,\sigma'}^*P=0\text{ as a germ at }\theta'.
\end{equation}
\end{enumerate}
Then for every $v\in R_{r+m}(\sigma,\sigma')$ with $\mathsf s(v)=y$ and
$\mathsf t(v)=z$ there is a biholomorphic germ $h\colon(Y,y)\to(Z,z)$.
with $h^*\sigma'=\sigma$ and $\jet_y^\ell h=\pi_{r+m,\ell}(v)$.
\end{proposition}

\begin{proof}
The idea is to turn the jet $v\in R_{r+m}(\sigma,\sigma')$ into a holomorphic section of
$R_{r+1}(\sigma,\sigma')$ near $y\in Y$, and then to apply
Proposition~\ref{prop:transport}. The section is built from the frame maps:
the jet $v\in R_{r+m}(\sigma,\sigma')$ and hypothesis (iii) show that $q_{r,\sigma'}: P_{r+1}(Z)\rightarrow\mathbb{P}(E_r)$ lands in $\mathcal Z$ near $\theta'$, and the
smoothness of $q_{r,\sigma}: P_{r+1}(Y)\rightarrow\mathcal Z$ in hypothesis (ii) allows us to lift.

Let $g\colon(Z,z)\to(Y,y)$ be a local biholomorphism representing $v^{-1}$.
Since $v\in R_{r+m}(\sigma,\sigma')$, the equivalence
\eqref{eq:preservation-defect} shows that the pairs $g^*\sigma$ and
$\sigma'$ agree on $(z/Z)_{r+m-1}$. For $(r+1)$-frames $\theta\in P_{r+1}(Z)$ over points of $Z$ near $z$, define
$g_*(\theta)\coloneqq g\circ\theta\in P_{r+1}(Y)$. Because
$(g\circ\theta)^*\sigma=\theta^*(g^*\sigma)$, we have
\[
 q_{r,\sigma}\circ g_*=q_{r,g^*\sigma},\qquad \pi_Y\circ g_*=g\circ\pi_Z.
\]

We first compare $\revnotation{q_{r,\sigma}}\circ g_*$ with $\revnotation{q_{r,\sigma'}}$. Near $\theta'\in P_{r+1}(Z)$, let $\mathcal I_z$
be the ideal of $\pi_Z^{-1}(z)$ in $P_{r+1}(Z)$, and let $T_m$ be the closed
subspace defined by $\mathcal I_z^m$. 
The universal frame is a morphism
$P_{r+1}(Z)\to J_{r+1}^*(\C^d,Z)$ with source map $\mathsf{s}_T=0$ and target map $\mathsf{t}_T=\pi_Z$. Applying \eqref{eq:jet-evaluation-order} to it, we get
$\mathsf{ev}_r^*\mm_z^{r+m}\subset\mathcal I_z^m$, where $\mathsf{ev}_r: P_{r+1}(Z)\times (0/\mathbb{C}^d)_r\rightarrow Z$ is the evaluation map. Now $\mathsf{ev}_r$
maps $T_m\times(0/\C^d)_r$ into $(z/Z)_{r+m-1}$. On this thickening
$g^*\sigma$ and $\sigma'$ agree, so the pullbacks of the two pairs by the
universal frame agree on $T_m\times(0/\C^d)_r$. This says
\begin{eqnarray}\label{eqn:mod Izm}
 \revnotation{q_{r,\sigma}}\circ g_*\equiv \revnotation{q_{r,\sigma'}}\pmod{\mathcal I_z^m}.
\end{eqnarray}
In particular $\revnotation{q_{r,\sigma'}}(\theta')=\revnotation{q_{r,\sigma}}(g_*\theta')\in\mathcal Z$, since $m\geq1$ and $\theta'\in P_{r+1}(Z)$ is over $z$.

Since the image of
$q_{r,\sigma}\circ g_*$ is contained in $\mathcal Z$, we have $(\revnotation{q_{r,\sigma}}\circ g_*)^*P=0$ for $P\in H^0(\PP(E_r),\mathcal I_{\mathcal Z}(e))$. By \eqref{eqn:mod Izm}, we have
$\revnotation{q_{r,\sigma'}^*}P\in\mathcal I_z^m\,\revnotation{q_{r,\sigma'}^*}\OO(e)$. Since $\theta'\in\pi_Z^{-1}(z)$, we have $\mathcal I_z^m\subset\mm_{\theta'}^m$ and thus $\jet_{\theta'}^{m-1}(\revnotation{q_{r,\sigma'}^*}P)=0$.
By \eqref{eq:target-jet-detection}, the section $q_{r,\sigma'}^*P$ vanishes as a germ at $\theta'$. 
As $\mathcal I_{\mathcal Z}(e)$ is globally generated, the polynomials $P$ generate
$\mathcal I_{\mathcal Z}$ near $\revnotation{q_{r,\sigma'}}(\theta')$ after dividing by a local
generator of $\OO(e)$. Hence $\revnotation{q_{r,\sigma'}}$ sends a neighborhood of $\theta'$ into $\mathcal Z^{\an}$.

Next we lift. Choose a local section $\vartheta\colon O'\to P_{r+1}(Z)$ of
$\pi_Z$ with $\vartheta(z)=\theta'$, where the neighborhood $O'\ni z$ is small enough that
$\revnotation{q_{r,\sigma'}}\circ\vartheta$ takes values in $\mathcal Z^{\an}$. 
By hypothesis
\textup{(ii)}, the morphism $q_{r,\sigma}$ is smooth at $g_*(\theta')$. Moreover, the image $q_{r,\sigma}(g_*\theta')=q_{r,\sigma'}(\theta')=q_{r,\sigma'}(\vartheta(z))$ is contained
in the smooth locus of $\mathcal Z$. 
Hence the fiber product
\[
 M\coloneqq O'\times_{\mathcal Z^{\an}}P_{r+1}(Y)^{\an},
\]
formed with $\revnotation{q_{r,\sigma'}}\circ\vartheta$ and $\revnotation{q_{r,\sigma}}$, is a manifold near
$(z,g_*\theta')$. The projection $M\to O'$ is a submersion near
$(z,g_*\theta')$. By \eqref{eqn:mod Izm}, we have $(\revnotation{q_{r,\sigma}}\circ g_*\circ\vartheta)|_{(z/Z)_1} = (\revnotation{q_{r,\sigma'}}\circ\vartheta)|_{(z/Z)_1}$.
Then we get a morphism
$(\mathrm{id},g_*\circ\vartheta): (z/Z)_1\to M$, which is a section of $M\to O'$ over $(z/Z)_1$. In
submersion coordinates $M\simeq O'\times F$, such a section is the
$1$-jet at $z$ of a map $O'\to F$, and we extend it by its Taylor
polynomial to a holomorphic section of $M\to O'$. Let
$\widetilde\vartheta\colon O'\to P_{r+1}(Y)$ be the composition of this
section with the projection of $M$ to $P_{r+1}(Y)^{\an}$ (shrinking $O'$ if
necessary). Then
\[
 \revnotation{q_{r,\sigma}}\circ\widetilde\vartheta=\revnotation{q_{r,\sigma'}}\circ\vartheta,
 \qquad
 \jet_z^1\widetilde\vartheta=\jet_z^1(g_*\circ\vartheta).
\]

We now produce the section. For $z_1\in O'$, define
\[
 f'(z_1)\coloneqq \widetilde\vartheta(z_1)\circ\vartheta(z_1)^{-1}\in J_{r+1}^*(Z, Y),
 \qquad \mathsf t\circ f'=\pi_Y\circ\widetilde\vartheta: O'\rightarrow Y.
\]
Since $q_{r,\sigma'}(\vartheta(z_1))=q_{r,\sigma}(\widetilde\vartheta(z_1))$,
the criterion for frame maps above
gives $f'(z_1)\in R_{r+1}(\sigma',\sigma)$. Since $\pi_Y\circ g_*\circ\vartheta=g\circ\pi_Z\circ\vartheta=g$, we have
\[
 \revnotation{\jet_z^1(\mathsf t\circ f')}=\jet_z^1(\pi_Y\circ g_*\circ\vartheta)=\jet_z^1g.
\]
Hence,
$\mathsf t\circ f'$ is a local biholomorphism near $z$. 
Inverting the jets $f'(z_1)$, we
obtain a holomorphic section of $\mathsf s$ near $y$ defined by
\[
 \revnotation{f(y_1)\coloneqq f'\bigl((\mathsf t\circ f')^{-1}(y_1)\bigr)^{-1}}\in R_{r+1}(\sigma,\sigma').
\]
In particular, $\mathsf t\circ f=\revnotation{(\mathsf t\circ f')^{-1}}$.
The inverse of an element of $R_{r+1}(\sigma',\sigma)$ lies in
$R_{r+1}(\sigma,\sigma')$, as follows from
\eqref{eq:preservation-defect}. Since $\jet_z^1\widetilde\vartheta$ is
given, $\widetilde\vartheta(z)=g_*(\theta')$ and hence
$f'(z)=g\circ\theta'\circ\theta'^{-1}=\jet_z^{r+1}g$. It follows that
$f(y)=(\jet_z^{r+1}g)^{-1}=\pi_{r+m,r+1}(v)$, and $d(\mathsf t\circ f)_y$ is
invertible.

Note that $k\leq r$. Thus $\pi_{r+1,k+1}\circ f$ is a holomorphic section of
$\mathsf s$ with values in $R_{k+1}(\sigma,\sigma')$, and its base map
$\mathsf t\circ f$ has invertible differential at $y$. By hypothesis
\textup{(i)}, we can apply Proposition~\ref{prop:transport}. This gives
a biholomorphic germ $h\colon(Y,y)\to(Z,z)$ with $h^*\sigma'=\sigma$ and
$\jet_y^\ell h=\pi_{r+1,\ell}\bigl(f(y)\bigr)=\pi_{r+m,\ell}(v)$,
as claimed.
\end{proof}

\section{Uniformity on Fano manifolds}\label{sec:bounded}

This section is devoted to the proof of Theorem \ref{thm:main} and Corollary \ref{cor:global}. Throughout we
assume $n\geq2$, since the case $n=1$ is trivial.

\subsection{Bounded families and frame maps}

\begin{lemma}\label{lem:full-bounded-families}
There are finitely many algebraic diagrams
\[
 \mathcal H_j\xleftarrow{\ \rho_j\ }\mathcal U_j
       \xrightarrow{\ \mu_j\ }\mathcal X_j
 \quad\text{over }S_j,\qquad j\in J,
\]
with the following properties.
\begin{enumerate}
\item Each $S_j$ is smooth integral and $\mathcal X_j\to S_j$ is a
smooth projective family of Fano $n$-folds.
\item The space $\mathcal H_j$ is the full relative Hilbert locus of
smooth standard rational curves $C$ in the fibers $X$ of
$\mathcal X_j\to S_j$ with $p_j:=\deg N_{C/X}$. The morphism
$\mathcal H_j\to S_j$ is smooth. The universal family $\rho_j$ is
smooth and proper with geometric fibers $\PP^1$, and
$(\rho_j,\mu_j)\colon\mathcal U_j\to\mathcal H_j\times_{S_j}\mathcal X_j$
is a closed immersion.
\item The morphism $\mathcal U_j\to S_j$ is smooth of relative
dimension $n+p_j$ and $\mu_j\colon\mathcal U_j\to\mathcal X_j$ is
smooth of relative dimension $p_j$. Let
$D_{\rho_j}:=T_{\mathcal U_j/\mathcal H_j}$ and
$D_{\mu_j}:=T_{\mathcal U_j/\mathcal X_j}$. Then
$\sigma_j:=(D_{\rho_j},D_{\mu_j})$ is a pair of subbundles of
$T_{\mathcal U_j/S_j}$ of ranks $(1, p_j)$ and
$D_{\rho_j}\cap D_{\mu_j}=0$.
\item Let $X$ be a Fano $n$-fold and $C\subset X$ a smooth standard
rational curve. 
Then there exist $j\in J$, a point $s\in S_j$ and an
isomorphism of $X$ with the fiber of $\mathcal X_j$ over $s$, under
which $[C]$ is a point of $\mathcal H_j$.
\end{enumerate}
\end{lemma}

\begin{proof}
By \cite[Theorem~0.2]{KMM1992}, Fano $n$-folds form a bounded family. There is a projective morphism $\mathcal X\to S$ of finite type such that
every Fano $n$-fold is isomorphic to a fiber. By generic flatness and
Noetherian induction, we can stratify $S$ into finitely many smooth
integral locally closed subvarieties over which $\mathcal X\to S$ is
flat. Since smoothness and ampleness of the relative anticanonical bundle
are open conditions, the locus of smooth Fano $n$-fold fibers is open on each stratum. Restricting to these nonempty open subsets, we obtain
finitely many smooth projective families $\mathcal X_\alpha\to S_\alpha$
of Fano $n$-folds over smooth integral bases, such that every Fano
$n$-fold occurs as a fiber. For each $\alpha$, the relative anticanonical bundle
$\omega_{\mathcal X_\alpha/S_\alpha}^{-1}$ is relatively ample. Take $e_\alpha\geq1$ such that
$\omega_{\mathcal X_\alpha/S_\alpha}^{-e_\alpha}$ is relatively very
ample.

For each $\alpha$ and each $0\leq p\leq n-1$, let $j:=(\alpha,p)$,
$S_j:=S_\alpha$, $\mathcal X_j:=\mathcal X_\alpha$ and $p_j:=p$, and let
$\mathcal H_j$ be the locus of smooth standard rational curves $C$ with
$\deg N_{C/X}=p$ in the relative Hilbert scheme of $\mathcal X_j\to S_j$
with Hilbert polynomial $e_\alpha(p+2)m+1$ with respect to
$\omega_{\mathcal X_j/S_j}^{-e_\alpha}$. 
It is open by the openness of
smoothness and the semicontinuity of cohomology and of the splitting type, and it contains
every such curve in a fiber, as $-K_X\cdot C=p+2$. This gives
\textup{(i)}, \textup{(iv)} and the first assertion of \textup{(ii)}.
As $H^1(C,N_{C/X})=0$ for these curves, $\mathcal H_j\to S_j$ is smooth
\cite[I.2.10, I.2.12(1) and I.2.14(2)]{KollarRC}; so is $\rho_j$, being
flat with fibers $\PP^1$, and hence so is $\mathcal U_j\to S_j$. Since $\mathcal U_j$ and $\mathcal X_j$ are
smooth over $S_j$, the smoothness of $\mu_j$ can be checked at closed
points on the fibers over $S_j$ \cite[17.11.1]{EGAIV4}, where it holds by
Lemma~\ref{lem-universal}\textup{(ii)}--\textup{(iii)}. 
Since $h^0(C,N_{C/X})=n+p_j-1$, the relative dimensions of
$\mathcal H_j$ and $\mathcal U_j$ over $S_j$ are $n+p_j-1$ and
$n+p_j$, respectively. Thus $\mu_j$ has relative dimension $p_j$.
Finally,
$D_{\rho_j}\cap D_{\mu_j}=0$ because $(\rho_j,\mu_j)$ is a closed
immersion.
\end{proof}

We now turn to the projective images of the frame maps attached to a
smooth algebraic family. The following lemma bounds the degrees of
their defining equations uniformly, and identifies an open subset on
which these maps are smooth.

\begin{lemma}\label{lem:frame-images}
Let $Y\to S$ be a
smooth morphism of finite type and relative dimension $m$, where $S$ is a smooth integral algebraic variety. Let
$\sigma:=(D_1,D_2)$ be an algebraic pair of subbundles of $T_{Y/S}$ of
ranks $(e_1,e_2)$ such that $D_{1,y}\cap D_{2,y}=0$ for every $y\in Y$.
Fix $r\geq1$ and let $E_r$ be the representation defined in \eqref{eqn-Er} associated with
$(m,e_1,e_2)$. Consider the relative frame map $q_{r,\sigma}\colon P_{r+1}(Y/S)
 \longrightarrow S\times Q_r
 \subset S\times\PP(E_r)$.
For $s\in S$ and a connected component $Y_{s,\alpha}\subset Y_s$, let $Z_{s,\alpha}:=
 \overline{q_{r,\sigma_s}\bigl(P_{r+1}(Y_{s,\alpha})\bigr)}_{\red}
 \subset\PP(E_r)$.
Then the following hold for all $s$ and $\alpha$.
\begin{enumerate}
\item There is an integer $e\geq1$, independent of $s$ and $\alpha$,
such that $\mathcal I_{Z_{s,\alpha}}(e)$ is globally generated.
\item There is a dense open subset $V_{s,\alpha}\subset Y_{s,\alpha}$
such that at every frame over $V_{s,\alpha}$, the map $q_{r,\sigma_s}$
takes values in $Z_{s,\alpha}^{\mathrm{sm}}$ and is smooth as a
morphism to $Z_{s,\alpha}$.
\end{enumerate}
\end{lemma}

\begin{proof}
\textup{(i)} Since $P_{r+1}(Y/S) \to S$ is
smooth, the connected components of its geometric fibers are integral.
By \cite[Corollary~A.1.3 and Lemma~A.1.4(g)]{SV2022}, the varieties
$Z_{s,\alpha}\subset\PP(E_r)$ form a bounded family, i.e. there are a scheme
$T$ of finite type and a closed subscheme
$\mathcal Z\subset T\times\PP(E_r)$ whose fibers include all the
$Z_{s,\alpha}$. By the relative version of Serre's theorem, there is an
integer $e\geq1$ such that $\mathcal I_{\mathcal Z}(e)$ is generated by
relative global sections. Restricting to the fiber over a point $t\in T$
shows that $\mathcal I_{\mathcal Z_t}(e)$ is globally generated.
By choosing $t$ with $\mathcal Z_t=Z_{s,\alpha}$, we obtain the assertion.

\textup{(ii)} Fix $s$ and $\alpha$. Let $q\colon P_{r+1}(Y_{s,\alpha})\to Z_{s,\alpha}$
be the restriction of $q_{r,\sigma_s}$, which is a dominant map. Note that $P_{r+1}(Y_{s,\alpha})$ is smooth and irreducible. By the generic smoothness property, there is a dense
open subset $W\subset P_{r+1}(Y_{s,\alpha})$ such that $q(W)\subset Z_{s,\alpha}^{\mathrm{sm}}$ and $q|_W: W\rightarrow Z_{s,\alpha}^{\mathrm{sm}}$ is a smooth morphism. The frame projection
$\pi\colon P_{r+1}(Y_{s,\alpha})\to Y_{s,\alpha}$ is open, so
$V_{s,\alpha}:=\pi(W)$ is dense and open. By equivariance of
$q_{r,\sigma_s}$ and transitivity of $G_{r+1}$ on each fiber of
$\pi$, both properties hold at every frame over $V_{s,\alpha}$.
\end{proof}

\subsection{Proofs of Theorem~\ref{thm:main} and Corollary~\ref{cor:global}}

\begin{proof}[Proof of Theorem~\ref{thm:main}]
If $n=1$, we may
take $c(1):=1$, $H^o:=H$ and ${H'}^o:=H'$. Consider the cases when $n \geq 2$. We will
apply Proposition~\ref{prop:one-sided-jets} to the universal families
through $C$ and $C'$. Its conditions \textup{(i)} and \textup{(ii)} are
guaranteed by the choice of $H^o$ in Step~2, and condition
\textup{(iii)} is guaranteed by the choice of the constants in Step~1 and of
${H'}^o$ in Step~3.

\medskip
\noindent\emph{Step 1: the constants.} Let
$r:=\max_{1\leq p\leq n-1}m_{\mathrm{alg}}(1,n+p)$. For each
$1\leq p\leq n-1$ let $E_{r,p}$ be the representation given in \eqref{eqn-Er} for dimension $n+p$ and ranks
$(1,p)$. 
Let $e$ be the largest of the integers given by
Lemma~\ref{lem:frame-images}\textup{(i)} for the families
$\mathcal U_j\to S_j$ of Lemma~\ref{lem:full-bounded-families} with
$p_j>0$, so that $\mathcal I_{Z_{s,\alpha}}(e)$ is globally generated for
all their $Z_{s,\alpha}$. Put $W_{r,e,p}:=H^0(\PP(E_{r,p}),\OO(e))$, and
for each such $j$ let $m_j$ be the integer given by
Lemma~\ref{lem:uniform-sections} for $P_{r+1}(\mathcal U_j/S_j)\to S_j$
and the pullbacks of $W_{r,e,p_j}$ under $q_{r,\sigma_j}$. Set
\[
 m:=\max\bigl(\{2\}\cup\{\dim W_{r,e,p}\}_{1\leq p\leq n-1}
 \cup\{m_j\}_{p_j>0}\bigr),\qquad c(n):=r+m.
\]

\medskip
\noindent\emph{Step 2: the subset $H^o$.} Let $p$ be as in
Section~\ref{subsec:universal}, and let
$\kappa\colon H^{\mathrm{emb}}\to\operatorname{Hilb}(X)$ be the \'etale
map defined there. If $p=0$, put $H^o:=H^{\mathrm{emb}}$. If $p>0$,
by Lemma~\ref{lem:full-bounded-families}\textup{(ii)} and \textup{(iv)}
we may identify $X$ with a fiber $(\mathcal X_j)_s$ with $p_j=p$, so
that $\kappa(H^{\mathrm{emb}})\subset(\mathcal H_j)_s$. Being
irreducible, $\kappa(H^{\mathrm{emb}})$ lies in a connected component $K$
of $(\mathcal H_j)_s$. Let $K\xleftarrow{\rho}U\xrightarrow{\mu}X$ be
the part of $\mathcal U_j$ over $K$, a connected component of
$(\mathcal U_j)_s$, and $\sigma:=\sigma_j|_U$. By
Lemma~\ref{lem-universal}\textup{(ii)}, it is locally analytically the
Douady family. Lemma~\ref{lem:frame-images} and
Theorem~\ref{thm:malgrange} give integers $1\leq\ell\leq k\leq r$ and a
dense Zariski open subset $V\subset U$ at whose points conditions
\textup{(i)} and \textup{(ii)} of Proposition~\ref{prop:one-sided-jets}
hold, with the $e$ of Step~1. Put $H^o:=\kappa^{-1}(\rho(V))$. It
is a nonempty, hence dense, Zariski open subset of $H$, since
$\kappa(H^{\mathrm{emb}})$ and $\rho(V)$ are nonempty open subsets of
$K$, and it depends only on $(X,H)$.

\medskip
\noindent\emph{Step 3: the subset ${H'}^o$.} Let $H'$ be as in
\textup{(ii)} with universal family
$H'\xleftarrow{\rho'}U'\xrightarrow{\mu'}X'$. In particular, $U'$ is connected. 
By Lemma~\ref{lem-universal}\textup{(iii)}, $\sigma':=(\ker d\rho',\ker d\mu')$ has
ranks $(1,p')$ and zero intersection, where
$p':=\dim U'-n=\deg N_{C'/X'}$ for $[C']\in H'$. If $X'$ is Fano or
$p'\notin[1,n-1]$, set ${H'}^o:=H'$. Otherwise, by
Lemma~\ref{lem:target-regularity} there exists a dense open subset $V'\subset U'$ with
closed analytic complement such that for every frame $\theta'$ over $V'$ and every
$P\in W_{r,e,p'}$, the vanishing of
$\jet_{\theta'}^{m-1}(q_{r,\sigma'}^*P)$ implies that
$q_{r,\sigma'}^*P$ vanishes as a germ at $\theta'$. Since $\rho'$ is smooth, ${H'}^o:=\rho'(V')$ is a dense open subset of $H'$.
The complement
$\{h'\mid U'_{h'}\subset U'\setminus V'\}$ is closed analytic by the
upper semicontinuity of fiber dimension and Remmert's proper mapping
theorem. In the algebraic case of \textup{(ii)}, $V'$ and hence
${H'}^o$ are Zariski open by Lemma~\ref{lem:target-regularity}.
In all cases ${H'}^o$ depends only on $(X',H')$.

\medskip
\noindent\emph{Step 4: the equivalence.} The implication
``$\Leftarrow$'' is clear. Conversely, let
$\eta\colon(C/X)_{c(n)}\to(C'/X')_{c(n)}$ be an isomorphism, where $[C]\in H^o$ and $C'$ is
as in \textup{(i)} or \textup{(ii)}. By
\eqref{eq:forced-normal-bundle}, $C'$ is a smooth standard rational curve
of normal degree $p$. If $p=0$, both germs are isomorphic to that of
$\PP^1\times\{0\}$ in $\PP^1\times\C^{n-1}$ by
Lemma~\ref{lem-universal}\textup{(iv)}, and the conclusion holds. 

Now we assume $p>0$, and set $h:=\kappa([C])$. Then $C=\mu(U_h)$. Let $K'$ be a connected neighborhood of $h':=[C']$
in $\operatorname{Douady}(X')$ consisting of smooth standard curves, with
$K'\subset H'$ in case \textup{(ii)}. Define $U'$ and $\sigma'$ over
$K'$ as in Step~3. We choose $V'\subset U'$ meeting $U'_{h'}$ such that
\eqref{eq:target-jet-detection}, hence condition \textup{(iii)} of
Proposition~\ref{prop:one-sided-jets}, holds at every frame over $V'$.

In case \textup{(i)} of Theorem~\ref{thm:main}, $X'$ is Fano.
Shrinking $K'$ if
necessary, we may apply Lemma~\ref{lem:full-bounded-families}\textup{(iv)} and
Lemma~\ref{lem-universal}\textup{(ii)} to identify $U'$ with an open subset of some
$(\mathcal U_{j'})_{s'}^{\an}$ with $p_{j'}=p$, which is compatible
with $\sigma'$. We take $V':=U'$ and use $m\geq m_{j'}$.
In case \textup{(ii)} of Theorem~\ref{thm:main}, we may assume
that $X'$ is not Fano, since otherwise \textup{(i)} applies.
We have $p'=p$. Take for $V'$ the part over $K'$ of the subset
of Step~3, which meets $U'_{h'}$ because $h'\in{H'}^o$.

In both cases (i) and (ii) of Theorem \ref{thm:main}, $U_h\setminus V$ is finite and
$U'_{h'}\cap V'$ is a nonempty open subset of $U'_{h'}$.
Thus there are $u\in U_h\cap V$ and
$u'\in U'_{h'}\cap V'$ with $\eta_0(\mu(u))=\mu'(u')$, where
$\eta_0:=\eta|_C$. By
Lemma~\ref{lem:transfer-continuation}\textup{(i)}, $\eta$ induces
$v\in R_{c(n)}(\sigma,\sigma')$ with $\mathsf s(v)=u$ and
$\mathsf t(v)=u'$. As $c(n)=r+m$, $k\leq r$ and $m\geq2$,
Proposition~\ref{prop:one-sided-jets} gives a biholomorphic germ
$g\colon(U,u)\to(U',u')$ with $g^*\sigma'=\sigma$. 
Since the standard
normal bundles are separating for $p>0$,
Lemma~\ref{lem:transfer-continuation}\textup{(ii)} turns $g$ into an
equivalence $(C/X)_{\an}\simeq(C'/X')_{\an}$.

Finally, in the algebraic variants $(C/X)_{c(n)}$ and $(C'/X')_{c(n)}$
are proper $\C$-schemes, so they are isomorphic as schemes if and only if
they are isomorphic as complex spaces
\cite[Exp.~XII, Corollaire~4.5]{SGA1}.
\end{proof}

Let us turn to prove Corollary~\ref{cor:global} now.

\begin{proof}[Proof of Corollary~\ref{cor:global}]
We may assume $n \geq 2$. Let
\[
 H\xleftarrow{\rho}U\xrightarrow{\mu}X,\qquad
 H'\xleftarrow{\rho'}U'\xrightarrow{\mu'}X'
\]
be the normalized universal families, with total VMRTs
$\mathcal C\subset\PP(T_X)$ and $\mathcal C'\subset\PP(T_{X'})$.
For general $x\in X$, $\mathcal C_x$ is
irreducible of dimension $p:=\dim H_x$ by
Section~\ref{subsec:universal}.  As $X$ has Picard number one,
$\mathcal C_x$ is not a proper linear subspace of $\PP(T_xX)$ by
\cite[Proposition~5]{Hwang2003}. So either
$\mathcal C_x=\PP(T_xX)$ or $\mathcal C_x$ is nonlinear. In both
cases $p\geq1$ since $n\geq2$. By Theorem~\ref{thm:smoothness}, a
general member of $H$ is smooth.

Fix $[C]\in H^o$ and $[C']\in H'$ such that
$(C/X)_{c(n)}\simeq(C'/X')_{c(n)}$.
By Theorem~\ref{thm:main}, there is a biholomorphism
$\varphi_0\colon\Omega\to\Omega'$ between connected neighborhoods
of $C$ and $C'$ such that $\varphi_0(C)=C'$.
This implies that $C'$ is a smooth standard rational curve
 and $\dim H'=\dim H=n+p-1$. By Section~\ref{subsec:universal},  $\mathcal C'_{x'}$ has pure dimension $p$ for general $x'\in X'$.

\medskip
\noindent\emph{Case 1: $\mathcal C_x=\PP(T_xX)$ for general $x$.}
Then $p=n-1$ and $X\simeq\PP^n$ by the theorem of
Cho--Miyaoka--Shepherd-Barron \cite{CMSB}. As $\mathcal C'_{x'}$
is a closed subvariety of $\PP(T_{x'}X')$ of pure dimension $n-1$, we
also have $\mathcal C'_{x'}=\PP(T_{x'}X')$, which gives
$X'\simeq\PP^n$. Both families have anticanonical degree $p+2=n+1$,
so they are the families of lines.  Now
\cite[Theorem~7.6]{Hwang2021} shows that $\varphi_0$ extends to a
biregular isomorphism $\varphi\colon X\to X'$.

\medskip

\noindent\emph{Case 2: $\mathcal C_x$ is nonlinear for general $x$.}
As $\rho$ is proper, the local Douady identifications of
Section~\ref{subsec:universal} give a connected neighborhood
$[C]\in B\subset H^{\mathrm{emb}}$ such that $\varphi_0$ maps every curve
parametrized by $B$ onto a member of $H'$. Since $\mu$ is a submersion
along these curves, their union is a nonempty open subset of $\Omega$;
let $O$ be a connected open subset of it consisting of general points of
$X$. For $x\in O$, the tangent directions at $x$ of the curves of $B$
through $x$ form the image under $\tau_x$ of a nonempty open subset of
the irreducible variety $U_x$, hence a Zariski dense subset of
$\mathcal C_x$, and $\PP(d\varphi_0)$ maps them into the closed set
$\mathcal C'$. Therefore
$\PP(d\varphi_0)(\mathcal C|_O)\subset\mathcal C'|_{\varphi_0(O)}$. As
both sides have pure dimension $n+p$ by Section~\ref{subsec:universal},
$\PP(d\varphi_0)$ maps each irreducible component of $\mathcal C|_O$
biholomorphically onto an irreducible component of
$\mathcal C'|_{\varphi_0(O)}$. 
By the Cartan--Fubini extension theorem of Hwang and Mok
\cite{HwangMok2001}, in the form stated in
\cite[Theorem~9, p.~188]{Mok2008}, $\varphi_0|_O$ extends to a
biholomorphism $\varphi\colon X\to X'$. By the identity theorem,
$\varphi$ agrees with $\varphi_0$ on the connected neighborhood
$\Omega$, so $\varphi(C)=C'$.
\end{proof}

\appendix
\section{Algebraic free families of compact submanifolds}
\label{sec:free-families}

As an illustration of our method, we prove a uniform version of \cite[Theorem~7.1]{Hwang2021} for
algebraic free families, where the order depends only on the dimension of the
universal family and the comparison family may be analytic. As in the
proof of Theorem~\ref{thm:main}, we apply Malgrange's theorem to the
pair of distributions on the universal family. Here,  the
isomorphism of finite neighborhoods over the parameter space supplies
the required holomorphic section directly.

\begin{proposition}\label{prop:algebraic-free-families}
In Theorem~\ref{thm-Hwang}, assume in addition that $X$ is
quasi-projective and $\mathcal K=H^{\an}$ for a connected
Zariski open subset $H\subset\operatorname{Hilb}(X)$ whose
members are connected. Let $U\to H$ be the universal family,
with $\dim U\geq1$. Then one may take
$\ell(\mathcal K)=m_{\mathrm{alg}}(1,\dim U)+1$.
\end{proposition}

\begin{proof}
Let $\ell\coloneqq m_{\mathrm{alg}}(1,\dim U)+1$.
Let $\mathcal K',B,B',f,\widetilde f_\ell$ be as in
Theorem~\ref{thm-Hwang} for this value of $\ell$.
Write $H\xleftarrow{\rho}U\xrightarrow{\mu}X$ and
$\mathcal K'\xleftarrow{\rho'}\mathcal U'\xrightarrow{\mu'}X'$
for the universal families and let $\mathcal U=U^{\an}$.
 By hypothesis and the Hilbert--Douady comparison
\cite[Proposition~5.3]{Simpson1994}, $\mathcal K$ is a free family
in $X^{\an}$ with universal family $\mathcal U$.
Freeness implies that $H$ and the morphisms $\rho,\mu$ are smooth.
Since $H$ and the fibers of $\rho$ are connected, $U$ is smooth
and irreducible.

The map $\widetilde f_\ell$ induces a biholomorphism
$\widetilde f_0\colon\mathcal U|_B\to\mathcal U'|_{B'}$.
Let $\sigma\coloneqq(\ker d\rho,\ker d\mu)$ be the algebraic pair
on $U$ and let $\sigma'\coloneqq(\ker d\rho',\ker d\mu')$.
For $b\in B$, let $A\subset X$ and $A'\subset X'$ be the members
parametrized by $b$ and $f(b)$, respectively.
By restricting $\widetilde f_\ell$, we obtain  an isomorphism
$\eta_b\colon(A/X)_\ell\to(A'/X')_\ell$.
By \cite[Lemma~3.3]{Hwang2021}, $\eta_b$ induces isomorphisms
\[
 \eta_{\mathcal K,b}\colon(b/\mathcal K)_\ell
 \xrightarrow{\ \sim\ }(f(b)/\mathcal K')_\ell,
 \qquad
 \eta_{\mathcal U,b}\colon(\mathcal U_b/\mathcal U)_\ell
 \xrightarrow{\ \sim\ }(\mathcal U'_{f(b)}/\mathcal U')_\ell
\]
which commute with $\rho,\rho'$ and with $\mu,\mu'$.

These isomorphisms depend holomorphically on $b$.
To see this, apply the same Douady classifying construction over
$T=(\Delta_B/B\times B)_\ell$ with projections $\pr_1,\pr_2$.
The $\pr_2$-pullback of $\mathcal U|_B$ lies in the
$\pr_1$-pullback of $\mathcal U_\ell|_B$, since the diagonal ideal
on $T$ has $(\ell+1)$-st power zero.
The image of this family under $\pr_1^*\widetilde f_\ell$ is proper
and flat over $T$. Its classifying map and induced map of universal
families restrict on each $\pr_1$-fiber to
$\eta_{\mathcal K,b}$ and $\eta_{\mathcal U,b}$.

For $u\in\mathcal U|_B$, restricting $\eta_{\mathcal U,\rho(u)}$
to the $\ell$-th neighborhood of $u$ defines a holomorphic section
\[
 s\colon\mathcal U|_B\longrightarrow R_\ell(\sigma^{\an},\sigma'),
 \qquad
 s(u)\coloneqq\eta_{\mathcal U,\rho(u)}\big|_{(u/\mathcal U)_\ell},
\]
with $\mathsf t\circ s=\widetilde f_0$.

The isomorphism of first neighborhoods identifies the normal
bundles of corresponding members. Since the members of $\mathcal K$
are connected and have separating normal bundles, the same holds
for the members of $B'$.

By Theorem~\ref{thm:malgrange}, there are a dense Zariski open subset
$V\subset U$ and integers $1\leq c\leq k\leq\ell-1$ such that
$R_k(\sigma,\sigma)|_{V\times V}\to\overline R_c|_{V\times V}$
is a smooth surjection onto an involutive equation.
The set $V^{\an}$ is dense in $U^{\an}$ and $\mathcal U|_B$
is a nonempty open subset of $U^{\an}$.
Hence we can choose $u\in V^{\an}\cap\mathcal U|_B$.
Shrinking to a neighborhood of $u$, we restrict $s$ to it and
compose with the projection to $R_{k+1}(\sigma^{\an},\sigma')$.
This is possible because $k+1\leq\ell$.
Since $\mathsf t\circ s=\widetilde f_0$ is a biholomorphism,
Proposition~\ref{prop:transport} gives a biholomorphic germ
$g\colon(U^{\an},u)\to(\mathcal U',\widetilde f_0(u))$
with $g^*\sigma'=\sigma^{\an}$.

Finally, by \cite[Proposition~3.3(iii)--(iv)]{Hwang2019},
applied to the restricted families over $B$ and $B'$, the germ $g$
extends along the fiber $\mathcal U_{\rho(u)}$ to an equivalence
of analytic neighborhoods of $\mu(\mathcal U_{\rho(u)})\subset X$
and of the corresponding member in $X'$.
\end{proof}

\end{document}